\documentclass[11pt,reqno]{amsart}
\usepackage{amssymb}
\usepackage[hidelinks]{hyperref}
\hypersetup{pdfauthor={Bin Liu and Bo Yang},pdftitle={Finite-time blowup for focusing nonlinear Schr\"odinger equations with 0 < s\_c <= 1/2}}
\numberwithin{equation}{section}
\newtheorem{theorem}{Theorem}[section]
\newtheorem{proposition}[theorem]{Proposition}
\newtheorem{lemma}[theorem]{Lemma}
\newtheorem{corollary}[theorem]{Corollary}
\theoremstyle{remark}
\newtheorem{remark}[theorem]{Remark}
\newcommand{\R}{\mathbb R}
\newcommand{\dd}{\,d}
\newcommand{\im}{\operatorname{Im}}
\newcommand{\re}{\operatorname{Re}}
\newcommand{\supp}{\operatorname{supp}}
\newcommand{\ind}{\mathbf{1}}
\newcommand{\ip}[2]{\langle #1,#2\rangle}

\title[Finite-time blowup for focusing NLS with $0<s_c\le 1/2$]{Finite-time blowup for focusing nonlinear Schr\"odinger equations with $0<s_c\le 1/2$}
\author[Bin Liu]{Bin Liu}
\address{School of Mathematics and Statistics, Huazhong University of Science and Technology, Wuhan 430074, Hubei, P. R. China; Hubei Key Laboratory of Engineering Modeling and Scientific Computing, Huazhong University of Science and Technology, Wuhan 430074, Hubei, P. R. China}
\email{binliu@mail.hust.edu.cn}
\author[Bo Yang]{Bo Yang$^*$}
\address{School of Mathematics and Statistics, Huazhong University of Science and Technology, Wuhan 430074, Hubei, P. R. China; Hubei Key Laboratory of Engineering Modeling and Scientific Computing, Huazhong University of Science and Technology, Wuhan 430074, Hubei, P. R. China}
\email{boyang\_0717@hust.edu.cn}
\thanks{$^*$Corresponding author.}
\date{}
\subjclass[2020]{Primary 35Q55, 35B44; Secondary 35A15, 35B40, 49J40}
\keywords{Focusing nonlinear Schr\"odinger equation, finite-time blowup, ground-state threshold, slope-constrained projection, logarithmic averaging}

\begin{document}
\begin{abstract}
We prove finite-time blowup in both time directions for the focusing
nonlinear Schr\"odinger equation $i\partial_t u+\Delta u+|u|^\alpha u=0$
on $\R^d$ in the range $d\ge2$ and $4/d<\alpha\le 4/(d-1)$,
corresponding to scaling-critical Sobolev index $0<s_c\le 1/2$, where
$s_c=d/2-2/\alpha$. More precisely, let $M(u)$ and $E(u)$ denote the
mass and energy of a solution $u$, let $Q$ be the positive ground
state of $-Q+\Delta Q+|Q|^\alpha Q=0$, and set
$\gamma=(1-s_c)/s_c$. For any initial data $u_0\in H^1(\R^d)$
satisfying $M(u)^\gamma E(u)<M(Q)^\gamma E(Q)$ and
$M(u)^\gamma\|\nabla u_0\|_{L^2_x}^2>M(Q)^\gamma\|\nabla Q\|_{L^2_x}^2$,
the corresponding maximal solution blows up in finite time in both
directions, and the length of its maximal interval of existence
satisfies the quantitative upper bound $C_\delta M(u)^{1/s_c}$, where
$\delta=1-(M(u)^\gamma E(u))_+/(M(Q)^\gamma E(Q))$ and $C_\delta>0$
depends only on $d$, $\alpha$, and $\delta$.
\end{abstract}
\maketitle

\section{Introduction}

\subsection{Background and motivation}
In this paper we study the focusing nonlinear Schr\"odinger
equation (NLS)
\begin{equation}\label{eq:nls}
 i\partial_t u+\Delta u+|u|^\alpha u=0,\qquad
 u(x,0)=u_0(x),\qquad u_0\in H^1(\R^d),
\end{equation}
where $u:\R^d\times I\to\mathbb{C}$ and the spatial dimension $d$ and
nonlinearity power $\alpha$ lie in the range
\begin{equation}\label{eq:range}
 d\ge2,\qquad \frac{4}{d}<\alpha\le\frac{4}{d-1}.
\end{equation}
The scaling symmetry
$u_\lambda(x,t)=\lambda^{2/\alpha}u(\lambda x,\lambda^2 t)$
($\lambda>0$) preserves the homogeneous Sobolev norm
$\dot H^{s_c}(\R^d)$ with critical index
\[
 s_c=\frac{d}{2}-\frac{2}{\alpha}.
\]
Condition \eqref{eq:range} is equivalent to $0<s_c\le 1/2$, which
sits inside the mass-supercritical, energy-subcritical regime
$0<s_c<1$. In this range, the local $H^1$ theory \cite{Caz,CW}
provides a unique maximal solution $u\in C(I;H^1(\R^d))$ on an open
interval $I=(-T_*,T^*)$ with $T_*,T^*\in(0,\infty]$, conserving both
mass and energy:
\[
 M(u)=\|u\|_{L^2_x}^2,\qquad
 E(u)=\frac12\|\nabla u\|_{L^2_x}^2
      -\frac{1}{\alpha+2}\|u\|_{L^{\alpha+2}_x}^{\alpha+2}.
\]
By conservation, we write $M(u)=M(u(t))=M(u_0)$ and
$E(u)=E(u(t))=E(u_0)$. Setting
\[
 \gamma=\frac{1-s_c}{s_c}\ge1,
\]
the scaling relations $M(u_\lambda)=\lambda^{-2s_c}M(u)$,
$E(u_\lambda)=\lambda^{2(1-s_c)}E(u)$, and
$\|\nabla u_\lambda(0)\|_{L^2_x}^2
 =\lambda^{2(1-s_c)}\|\nabla u_0\|_{L^2_x}^2$
show that the products $M(u)^\gamma E(u)$ and
$M(u)^\gamma\|\nabla u_0\|_{L^2_x}^2$ are invariant under scaling.

The global dynamics of \eqref{eq:nls} in $H^1(\R^d)$ are organized by
the unique positive radial ground state $Q\in H^1(\R^d)$ of the
elliptic equation
\[
 -Q+\Delta Q+|Q|^\alpha Q=0,\qquad x\in\R^d.
\]
The function $Q$ is smooth, decays exponentially at infinity, and has
minimal mass among all nonzero $H^1$ solutions \cite{Caz,Kwong,Weinstein}.
It generates the global standing wave $e^{it}Q(x)$ (as well as the
rescaled family $Q_\omega(x)=\omega^{1/\alpha}Q(\sqrt{\omega}\,x)$
for $\omega>0$, which preserves both $M(Q)^\gamma E(Q)$ and
$M(Q)^\gamma\|\nabla Q\|_{L^2_x}^2$). Below the ground-state threshold
$M(u)^\gamma E(u)<M(Q)^\gamma E(Q)$, the dynamics split into two
cases according to the size of $M(u)^\gamma\|\nabla u_0\|_{L^2_x}^2$,
following the energy-critical threshold dichotomy of Kenig and Merle
\cite{KM}.
When $M(u)^\gamma\|\nabla u_0\|_{L^2_x}^2<M(Q)^\gamma\|\nabla Q\|_{L^2_x}^2$,
every $H^1(\R^d)$ solution is global and scatters in both time
directions. This was first proved in the three-dimensional cubic case
($d=3$, $\alpha=2$) for radial data by Holmer and Roudenko
\cite{HRrad} and for general $H^1$ data by Duyckaerts, Holmer, and
Roudenko \cite{DHR}. It was later extended to the general
mass-supercritical, energy-subcritical setting by Fang, Xie, and
Cazenave \cite{FXC} and Guevara \cite{Guevara}. At the threshold
$M(u)^\gamma E(u)=M(Q)^\gamma E(Q)$, a classification of solutions
was established in \cite{DR10} for the three-dimensional cubic
equation and in \cite{CFR} for general mass-supercritical,
energy-subcritical powers. However, finite-time blowup in the case
$M(u)^\gamma\|\nabla u_0\|_{L^2_x}^2>M(Q)^\gamma\|\nabla Q\|_{L^2_x}^2$
still required radial symmetry or finite variance (see \cite{DR10}
and \cite[Theorem~1.3]{CFR}).

Our focus here is the blowup case below the ground-state threshold:
\begin{equation}\label{eq:hyp}
 M(u)^\gamma E(u)<M(Q)^\gamma E(Q),\qquad
 M(u)^\gamma\|\nabla u_0\|_{L^2_x}^2>M(Q)^\gamma\|\nabla Q\|_{L^2_x}^2.
\end{equation}
Under the first inequality in \eqref{eq:hyp}, the second inequality
is equivalent to $K(u_0)<0$ (see Lemma~\ref{lem:trapping}), where
\[
 K(v)=\|\nabla v\|_{L^2_x}^2
      -\frac{d\alpha}{2(\alpha+2)}\|v\|_{L^{\alpha+2}_x}^{\alpha+2}
\]
denotes the virial functional. Classical finite-time blowup theorems
require additional spatial decay or symmetry assumptions on $u_0$.
For negative energy, Glassey \cite{Glassey} proved blowup for
finite-variance data ($|x|u_0\in L^2(\R^d)$), while Ogawa and
Tsutsumi \cite{OT} proved blowup for radial $H^1$ data using a
localized virial identity. Under the sharper condition
\eqref{eq:hyp}, finite-time blowup was established for
finite-variance data in \cite{KRRT} (see also \cite{DR15} beyond the
threshold), for radial data in \cite{HRrad} in the three-dimensional
cubic case, and for cylindrically symmetric data with
$x_3 u_0\in L^2(\R^3)$ in \cite[Theorem~1.3]{BF}.

In the mass-critical case, Merle and Rapha\"el \cite{MR} proved
finite-time blowup without radial symmetry or finite variance for
negative-energy $H^1$ data with mass slightly above that of the ground
state. In the mass-supercritical, energy-subcritical regime without
symmetry or finite-variance assumptions, however, much less was known
until recently. For arbitrary $H^1(\R^3)$ data satisfying
\eqref{eq:hyp} in the three-dimensional cubic case, Holmer and
Roudenko \cite[Theorem~1.1]{HR} proved a ``blowup or grow-up''
alternative (either $T^*<\infty$, or $T^*=\infty$ with
$\limsup_{t\to+\infty}\|\nabla u(t)\|_{L^2_x}=\infty$), and
conjectured that finite-time blowup always occurs (the
Holmer--Roudenko strong conjecture).
Similar alternatives were subsequently obtained for
general mass-supercritical, energy-subcritical powers by Akahori and
Nawa \cite{AN}, Guo \cite{Guo}, and Du, Wu, and Zhang \cite{DWZ}. In
particular, these cover the two-dimensional quintic equation ($d=2$,
$\alpha=4$), which shares the endpoint scaling index $s_c=1/2$. At the
threshold $M(u)^\gamma E(u)=M(Q)^\gamma E(Q)$, Gustafson and Inui
\cite{GI} obtained a similar blowup-or-grow-up result without
symmetry or finite variance.

In \cite{Yang}, the second author Yang resolved the Holmer--Roudenko
strong conjecture for the three-dimensional focusing cubic NLS via
the projection--averaging virial method, establishing the quantitative
bound $T_*+T^*\le C_\delta M(u)^2$ without radial symmetry or finite
variance. However, the argument in \cite{Yang} relies heavily on
features specific to the three-dimensional cubic equation, such as
persistence of Schwartz regularity and the exact transverse-slice
$L^4$ scaling.
The purpose of the present paper is to generalize this method to all
dimensions $d\ge2$ and powers $4/d<\alpha\le 4/(d-1)$ (equivalently,
$0<s_c\le 1/2$), working directly in the energy space $H^1(\R^d)$.

\subsection{Main results}
Our main theorem establishes finite-time blowup in both time
directions for arbitrary $H^1(\R^d)$ data under \eqref{eq:range} and
\eqref{eq:hyp}, together with a scale-invariant upper bound on the
total lifespan $T_*+T^*$.

\begin{theorem}\label{thm:main}
Let $u$ be the maximal $H^1(\R^d)$ solution of \eqref{eq:nls}, and
assume \eqref{eq:range} and \eqref{eq:hyp}. Set
\begin{equation}\label{eq:gap}
 \delta:=1-\frac{(M(u)^\gamma E(u))_+}{M(Q)^\gamma E(Q)}\in(0,1],
 \qquad s_+:=\max\{s,0\}.
\end{equation}
There exists a constant $C_\delta>0$, depending only on $d$,
$\alpha$, and $\delta$, such that
\begin{equation}\label{eq:lifespan}
 T_*+T^*\le C_\delta M(u)^{1/s_c}.
\end{equation}
In particular, $T_*,T^*<\infty$, and $\|\nabla u(t)\|_{L^2_x}\to\infty$
both as $t\uparrow T^*$ and as $t\downarrow -T_*$.
\end{theorem}

Taking $\delta=1$ in Theorem~\ref{thm:main} immediately yields
finite-time blowup when the energy
is nonpositive.

\begin{corollary}\label{cor:nonpositive}
Assume \eqref{eq:range}, and let $u_0\in H^1(\R^d)$ be nonzero with
$E(u_0)\le0$. Then the maximal solution $u$ of \eqref{eq:nls} blows up
in finite time in both time directions, and
\[
 T_*+T^*\le C M(u)^{1/s_c}
\]
for a constant $C>0$ depending only on $d$ and $\alpha$. In particular,
for the two-dimensional focusing quintic NLS ($d=2$, $\alpha=4$), we
have $T_*+T^*\le C M(u)^2$.
\end{corollary}

Observe that \eqref{eq:lifespan} is invariant under the scaling
$u\mapsto u_\lambda$, since $T_*+T^*$ and $M(u)^{1/s_c}$ both scale by
$\lambda^{-2}$ while $\delta$ is unchanged. In the three-dimensional
cubic case ($d=3$, $\alpha=2$, where $s_c=1/2$ and $\gamma=1$),
\eqref{eq:lifespan} recovers the $M(u)^2$ lifespan bound of
\cite{Yang}.

\subsection{Main ideas and outline of the proof}
For general $H^1(\R^d)$ data without radial symmetry or finite
variance, the classical virial
$\im\int_{\R^d}\bar u\,x\cdot\nabla u\dd x$ need not be finite. On
the other hand, fixed spatial cutoffs cannot track mass that
translates or splits arbitrarily in space, so the exterior nonlinear
loss cannot be absorbed into $K(u(t))$.

To overcome this difficulty for the three-dimensional cubic NLS, the
second author Yang \cite{Yang} introduced the projection--averaging
virial method. Fix a coordinate direction, and let $m$, $F$, and $p$
denote the marginal mass, cumulative mass, and marginal momentum. For
each level $\theta>0$, one projects $F/\theta$ in $L^2(\R)$ onto
functions with slope at most $1$ to obtain $g_\theta$, and then
averages $g_\theta$ logarithmically over $\theta\in[\theta_0,\theta_1]$
to define a bounded, mass-adaptive multiplier $G$. Projection
monotonicity and $\partial_t m+2\partial_z p=0$ yield
$\int_{\R}G_t p\dd z\le0$, while logarithmic averaging controls the
derivative error via a Fisher-type bound for a one-sided triangular
maximal function $m_{\triangle}$.

However, the proof in \cite{Yang} relies on three features of the
three-dimensional cubic equation: persistence of Schwartz regularity,
smoothness of the marginal density $m$, and the exact
transverse-slice $L^4$ scaling (which is linear in the transverse
kinetic energy). We remove these restrictions as follows.
\begin{itemize}
 \item \emph{Direct energy-space formulation.} For general $\alpha$,
  Schwartz persistence fails and slow tails of $m$ may exclude
  $F/\theta$ from a step-function affine space. Working directly in
  $H^1(\R^d)$, we use $\sqrt{m}\in H^1(\R)$ and $\partial_t F=-2p$ to
  show that
  \[
   F(\cdot,t)-F(\cdot,t_0)\in C^1(I;L^2(\R))
   \qquad(t_0\in I),
  \]
  so $F(\cdot,t)/\theta$ stays in the single affine space
  $F(\cdot,t_0)/\theta+L^2(\R;\R)$ for all $t\in I$ (see
  Lemmas~\ref{lem:marginal} and~\ref{lem:continuity}). We extend the
  multiplier construction, Fisher-type estimate, and $H^1\cap L^1$
  slope bounds directly to $m=f^2$ ($0\le f\in H^1(\R)$), and obtain
  the directional virial identity by testing the weak marginal
  momentum law against spacetime mollifications of $G$ (see
  Lemmas~\ref{lem:momentum} and~\ref{lem:virial_id}).
 \item \emph{Transverse-slice estimates and sublinear absorption.}
  For each $k\in\{1,\dots,d\}$, split $x=(z,y)\in\R\times\R^{d-1}$
  into the \emph{longitudinal} coordinate $z=x_k$ and
  \emph{transverse} coordinates $y\in\R^{d-1}$, and call $\{x_k=z\}$
  \emph{transverse slices}. Set $\beta:=(d-1)\alpha/4$. Applying the
  $(d-1)$-dimensional Gagliardo--Nirenberg and H\"older inequalities
  on slices (see Lemma~\ref{lem:slice}) together with the uniform
  lower bound $\|\nabla u(t)\|_{L^2_x}^2\ge A$ (see
  Lemma~\ref{lem:trapping}) gives, on $\{m\le\theta_1\}$,
  \[
   \begin{aligned}
    \int_{\{m\le\theta_1\}}|u|^{\alpha+2}\dd x
    &\le C\theta_1^{\alpha/2}
         M(u)^{1-\beta}\|\nabla_y u\|_{L^2_x}^{2\beta}\\
    &\le C\theta_1^{\alpha/2}
         \left(\frac{M(u)}{A}\right)^{1-\beta}
         \|\nabla u\|_{L^2_x}^2.
   \end{aligned}
  \]
  Condition \eqref{eq:range} is equivalent to
  $(d-1)/d<\beta\le1$; in particular, the upper restriction
  $\beta\le1$ allows us to choose $\theta_1$ and
  $L=\log(\theta_1/\theta_0)$ independently to absorb the nonlinear
  loss and the derivative error.
\end{itemize}
Combining these ingredients yields a generalized projection--averaging
virial method that applies directly to all $H^1(\R^d)$ solutions of
\eqref{eq:nls} in the full range $d\ge2$ and $0<s_c\le 1/2$.

The proof proceeds in two stages. First, Section~\ref{sec:multiplier}
constructs the one-dimensional multiplier and establishes the
Fisher-type and logarithmic averaging bounds for $m=f^2$ with
$0\le f\in H^1(\R)$. Section~\ref{sec:variational} then derives the
variational trapping bounds below the ground-state threshold and the
transverse-slice estimate (with Remark~\ref{rem:beyond} showing the
sharpness of $s_c=1/2$).

Second, Section~\ref{sec:virial} establishes the marginal regularity,
continuity equation, projection monotonicity, weak marginal momentum
law, and directional virial identity in $H^1(\R^d)$. Summing over
$k=1,\dots,d$ yields a locally absolutely continuous functional $J$
satisfying
\[
 J'(t)\le-\eta\|\nabla u(t)\|_{L^2_x}^2,\qquad
 |J(t)|\le C_J\|\nabla u(t)\|_{L^2_x}
\]
(see Proposition~\ref{prop:virial}). Finally, in
Section~\ref{sec:lifespan}, we integrate the resulting differential
inequality to obtain \eqref{eq:lifespan}, completing the proofs of
Theorem~\ref{thm:main} and Corollary~\ref{cor:nonpositive}.

\subsection{Generality of the method and further applications}
The generalized projection--averaging virial method developed here
does not rely on radial symmetry, finite variance, pseudoconformal
symmetry, or persistence of Schwartz regularity. Structurally, it
requires four ingredients:
\begin{enumerate}
 \item[(i)] a one-dimensional marginal continuity equation keeping
  $F(\cdot,t)$ in a single time-independent affine $L^2(\R)$ space,
  so that projection monotonicity gives $\int_{\R}G_t p\dd z\le0$;
 \item[(ii)] a weak marginal momentum law whose coordinate sum
  recovers the virial functional $K(u)$ up to a derivative error;
 \item[(iii)] a uniform negative virial bound and gradient lower
  bound along the flow;
 \item[(iv)] a transverse-slice estimate bounding the low-density
  nonlinear loss linearly by $\|\nabla u(t)\|_{L^2_x}^2$.
\end{enumerate}

Because of this structure, the framework applies to finite-time
blowup without symmetry or finite variance for other focusing models
sharing these properties. Natural examples include combined-power NLS
equations and coupled focusing NLS systems, where the total marginal
mass obeys a scalar continuity equation and generates a common
multiplier for all components.

A more delicate open direction is the partially periodic waveguide
geometry $\R^d\times\mathbb{T}^m$ with coordinates
$(x,y)\in\R^d\times\mathbb{T}^m$. Constructing the multiplier in each
noncompact coordinate $x_k\in\R$ and summing over $k=1,\dots,d$
produces the partial virial quantity
\[
 2\|\nabla_x u\|_{L^2_{x,y}}^2
 -\frac{d\alpha}{\alpha+2}\|u\|_{L^{\alpha+2}_{x,y}}^{\alpha+2},
\]
which omits the periodic kinetic energy
$\|\nabla_y u\|_{L^2_{x,y}}^2$. Thus, even if the low-density nonlinear loss can be controlled on
slices, proving finite-time blowup on waveguides still requires
showing that this partial virial functional remains negative and
coercive along the flow.

\section{Construction of the one-dimensional multiplier}\label{sec:multiplier}

Throughout this section we fix a one-dimensional mass density $m=f^2$,
where $f\in H^1(\R)$ is nonnegative and not identically zero. By the
Sobolev embedding $H^1(\R)\hookrightarrow C_0(\R)$, we have
\[
 m\in H^1(\R)\cap W^{1,1}(\R)\cap C_0(\R),\qquad
 m'=2ff'.
\]

Our goal is to adapt the one-dimensional multiplier construction of
\cite[Section~2]{Yang} from Schwartz densities to the $H^1$ setting of
this paper, and to establish the $H^1\cap L^1$ slope regularity
required for the weak virial analysis in Section~\ref{sec:virial}.

\subsection{The slope-constrained projection}\label{subsec:proj}
Let $M:=\int_{\R}m(z)\dd z>0$ be the total mass of $m$, and let
$F(z):=\int_{-\infty}^z m(s)\dd s$ be its cumulative mass.
Given a level $\theta>0$, consider the real affine space
$\mathcal H_\theta:=F/\theta+L^2(\R;\R)$ with the $L^2_z$ metric,
and its subset
\[
 \mathcal C_\theta:=\{v\in\mathcal H_\theta:\ v'\le1
                     \text{ in }\mathcal D'(\R)\}.
\]
Because the distributional inequality $v'\le1$ is preserved under
convex combinations and $L^2_{\mathrm{loc}}(\R)$ limits,
$\mathcal C_\theta$ is closed and convex in $\mathcal H_\theta$.

To verify that $\mathcal C_\theta$ is nonempty, use $m\in C_0(\R)$ to choose $R_1\ge M/(2\theta)$ such that
$m(z)\le\theta$ for all $|z|\ge R_1$, and define
\[
 v_0(z):=
 \begin{cases}
  F(z)/\theta, & |z|\ge R_1,\\
  \dfrac{F(R_1)+F(-R_1)}{2\theta}
   +\dfrac{F(R_1)-F(-R_1)}{2\theta R_1}\,z, & |z|<R_1.
 \end{cases}
\]
Then $v_0$ is continuous and piecewise $C^1$, with
$v_0'=m/\theta\le1$ on $\{|z|>R_1\}$ and constant slope
$(F(R_1)-F(-R_1))/(2\theta R_1)\le M/(2\theta R_1)\le1$ on
$(-R_1,R_1)$. Moreover, $v_0-F/\theta$ is continuous and supported in
$[-R_1,R_1]$, so $v_0\in\mathcal C_\theta$.

Consequently, $F/\theta$ admits a unique $L^2_z$ projection
$g_\theta\in\mathcal C_\theta$, characterized by the variational
inequality
\begin{equation}\label{eq:var}
 \ip{F/\theta-g_\theta}{v-g_\theta}_{L^2_z}\le0
 \qquad (v\in\mathcal C_\theta).
\end{equation}
To describe the slope of $g_\theta$, we recall from \cite{Yang} the
one-sided triangular averages and their supremum, defined for
$\sigma\in\{-1,1\}$ and $r>0$ by
\begin{equation}\label{eq:triangular}
 U_{\sigma,r}(z):=\frac{2}{r^2}\int_0^r(r-s)m(z+\sigma s)\dd s,
 \qquad m_{\triangle}(z):=\sup_{\sigma,r} U_{\sigma,r}(z).
\end{equation}
The function $m_{\triangle}$ satisfies the following elementary
properties:
\begin{enumerate}
 \item $m_{\triangle}\ge m$ on $\R$, as letting $r\downarrow0$ gives
 $U_{\sigma,r}(z)\to m(z)$.
 \item $m_{\triangle}>0$ on $\R$, because $m\ge0$ is continuous with
 $M>0$, so for every $z\in\R$ some one-sided interval from $z$ meets
 $\{m>0\}$.
 \item $m_{\triangle}(z)\to0$ as $|z|\to\infty$, since
 $U_{\sigma,r}(z)\le 2M/R$ for $r\ge R$ and
 $U_{\sigma,r}(z)\le\sup_{|w-z|\le R}m(w)$ for $r<R$.
 \item $m_{\triangle}$ is uniformly continuous on $\R$ (so
 $m_{\triangle}\in C_0(\R)$): since the weight $2(r-s)/r^2$ integrates
 to $1$ on $[0,r]$, for any $z_1,z_2\in\R$ we have
 \[
  \begin{aligned}
   |m_{\triangle}(z_1)-m_{\triangle}(z_2)|
   &\le\sup_{\sigma,r}|U_{\sigma,r}(z_1)-U_{\sigma,r}(z_2)|\\
   &\le\sup_{w\in\R}|m(w+z_1-z_2)-m(w)|,
  \end{aligned}
 \]
 which tends to $0$ as $|z_1-z_2|\to0$ since $m\in C_0(\R)$ is
 uniformly continuous.
\end{enumerate}

Before identifying the slope of $g_\theta$, we recall two standard
definitions. A continuous (resp.\ Lipschitz) \emph{representative} of a
measurable function on $\R$ is a continuous (resp.\ Lipschitz)
function that agrees with it almost everywhere (a.e.); when it exists,
it is unique, and a Lipschitz representative is differentiable a.e.
For a function $q:\R\to\R$ that is bounded above, its \emph{least
concave majorant} $\widehat q$ is the pointwise infimum of all concave
functions $w\ge q$ on $\R$, and its \emph{contact set} is
\[
 \mathcal K:=\{z\in\R:\ \widehat q(z)=q(z)\}.
\]

\begin{lemma}\label{lem:contact}
The projection $g_\theta$ has a Lipschitz representative satisfying
$0\le g_\theta\le M/\theta$ such that $g_\theta-F/\theta$ is compactly
supported, and its derivative is given a.e.\ by
\begin{equation}\label{eq:slope}
 g_\theta'(z)=
 \begin{cases}
  1,&m_{\triangle}(z)>\theta,\\
  m(z)/\theta,&m_{\triangle}(z)\le\theta.
 \end{cases}
\end{equation}
\end{lemma}

\begin{proof}
Consider the primitive
\[
 q(z):=\theta^{-1}\int_0^z F(s)\dd s-\frac12 z^2.
\]
Since $m\in C_0(\R)$ is nonnegative with total mass $M<\infty$, we
have $q\in C^2(\R)$, $q'=F/\theta-z$, $q''=m/\theta-1\in L^\infty(\R)$,
and $q(z)=-z^2/2+O(|z|)$ as $|z|\to\infty$. Let $\widehat q$ be the
least concave majorant of $q$, and set $D:=\widehat q-q\ge0$.

At any contact point $z\in\mathcal K=\{D=0\}$, the inequality
$\widehat q\ge q$ with $\widehat q(z)=q(z)$ and concavity of
$\widehat q$ force $\widehat q'(z)=q'(z)$. Hence $z\in\mathcal K$ if
and only if the tangent line $w\mapsto q(z)+q'(z)(w-z)$ lies above $q$
on $\R$. By Taylor's formula, for all $\sigma\in\{-1,1\}$ and $r>0$,
\[
 \begin{aligned}
  q(z+\sigma r)-q(z)-\sigma r q'(z)
  &=\int_0^r(r-s)\bigl(\theta^{-1}m(z+\sigma s)-1\bigr)\dd s\\
  &=\frac{r^2}{2}\bigl(\theta^{-1}U_{\sigma,r}(z)-1\bigr).
 \end{aligned}
\]
This directly gives $\mathcal K=\{m_{\triangle}\le\theta\}$, and
since $m_{\triangle}(z)\to0$ as $|z|\to\infty$, the open complement
$\Omega:=\{D>0\}=\{m_{\triangle}>\theta\}$ is bounded. By the
concave-majorant argument in \cite[Lemma~2.1]{Yang} (which uses only
these properties of $q$ and $m$), $\widehat q$ is affine on each
connected component of $\Omega$, $D\in C_c^1(\R)$, and the Lipschitz
function $g(z):=z+\widehat q'(z)$ satisfies $0\le g\le M/\theta$
together with \eqref{eq:slope}.

It remains to show that $g=g_\theta$ in
$\mathcal H_\theta=F/\theta+L^2(\R;\R)$. Since
\[
 g-F/\theta=\widehat q'-q'=D'\in C_c(\R),
\]
the difference $g-F/\theta$ is compactly supported, and
$0\le g'\le1$ a.e.\ gives $g\in\mathcal C_\theta$. Fix $v\in\mathcal C_\theta$. Approximating the nonnegative function
$D\in C_c^1(\R)$ uniformly in $C^1$ by nonnegative
$\varphi_n\in C_c^\infty(\R)$ with a common compact support, we pass
to the limit in
$-\int_{\R}v\varphi_n'\dd z\le\int_{\R}\varphi_n\dd z$ to obtain
$-\int_{\R}vD'\dd z\le\int_{\R}D\dd z$. On the other hand, since $g$
is Lipschitz with $g'=1$ on $\Omega=\{D>0\}$, integration by parts
gives $\int_{\R}gD'\dd z=-\int_{\R}g'D\dd z=-\int_{\R}D\dd z$. Using
$F/\theta-g=-D'$, we obtain
\[
 \ip{F/\theta-g}{v-g}_{L^2_z}
 =-\int_{\R}D'(v-g)\dd z
 \le\int_{\R}D\dd z-\int_{\R}D\dd z=0.
\]
By \eqref{eq:var}, we conclude that $g=g_\theta$ in $\mathcal H_\theta$.
\end{proof}

As \eqref{eq:slope} shows, the contact set at every level $\theta>0$
is determined by $m_{\triangle}$. To control the derivative error after
averaging in $\theta$, we next extend the Fisher-type estimate of
\cite[Lemma~2.2]{Yang} to densities with $\sqrt{m}\in H^1(\R)$.

\begin{lemma}\label{lem:fisher}
There exists an absolute constant $C_0>0$ such that
$m_{\triangle}\in H^1_{\mathrm{loc}}(\R)$ and
\begin{equation}\label{eq:fisher}
 \int_{\R}\frac{|m_{\triangle}'|^2}{m_{\triangle}}\dd z
     \le C_0\int_{\R}|(\sqrt m)'|^2\dd z.
\end{equation}
\end{lemma}

\begin{proof}
We first recall the argument of \cite[Lemma~2.2]{Yang} for a
nonnegative, nonzero function $f\in C_c^\infty(\R)$, where
$m=f^2\in\mathcal S(\R)$ and $m_{\triangle}$ is Lipschitz. At any
point $z$ where $m_{\triangle}$ is differentiable, if
$m_{\triangle}(z)=m(z)$ then $m_{\triangle}'(z)=m'(z)$ and hence
$|m_{\triangle}'(z)|/\sqrt{m_{\triangle}(z)}=2|f'(z)|$. If 
$m_{\triangle}(z)>m(z)$, the supremum in \eqref{eq:triangular} is
attained at some $(\sigma_0,r_0)$ with $\sigma_0\in\{-1,1\}$ and
$0<r_0<\infty$. Writing
$\overline m_{\sigma,r}(z):=r^{-1}\int_0^r m(z+\sigma s)\dd s$, a
direct computation gives
$\partial_r U_{\sigma,r}(z)=2r^{-1}(\overline m_{\sigma,r}(z)-U_{\sigma,r}(z))$
and
$\partial_z U_{\sigma,r}(z)=2\sigma r^{-1}(\overline m_{\sigma,r}(z)-m(z))$.
Optimality at $(\sigma_0,r_0)$ gives $\partial_r U_{\sigma_0,r_0}(z)=0$,
so $\overline m_{\sigma_0,r_0}(z)=m_{\triangle}(z)$ and
\[
 m_{\triangle}'(z)=\partial_z U_{\sigma_0,r_0}(z)
 =\frac{2\sigma_0}{r_0}\bigl(m_{\triangle}(z)-m(z)\bigr).
\]
On the closed interval $I_{r_0}$ between $z$ and $z+\sigma_0 r_0$,
since $f(z)\le\sqrt{m_{\triangle}(z)}\le\sup_{I_{r_0}}f$, factoring
$m_{\triangle}-m=(\sqrt{m_{\triangle}}+f)(\sqrt{m_{\triangle}}-f)$
yields
\[
 \frac{|m_{\triangle}'(z)|}{\sqrt{m_{\triangle}(z)}}
 \le\frac{4}{r_0}\bigl(\sup_{I_{r_0}}f-f(z)\bigr)
 \le\frac{4}{r_0}\int_{I_{r_0}}|f'(s)|\dd s,
\]
which is bounded by $4$ times the Hardy--Littlewood maximal function
of $|f'|$ at $z$. The $L^2_z$ boundedness of the maximal operator
then yields \eqref{eq:fisher} with an absolute constant $C_0>0$ (see
\cite[Lemma~2.2]{Yang} for full details).

For general nonnegative, nonzero $f\in H^1(\R)$, cutoff and
mollification yield nonnegative, nonzero
functions $f_n\in C_c^\infty(\R)$ converging to $f$ in $H^1(\R)$. Set
$m_n:=f_n^2$ and define $m_{\triangle,n}$ via \eqref{eq:triangular}.
Since $H^1(\R)\hookrightarrow L^\infty(\R)$ and the triangular weight
in \eqref{eq:triangular} has integral $1$, we obtain
\[
 \|m_{\triangle,n}-m_{\triangle}\|_{L^\infty_z}
 \le\|m_n-m\|_{L^\infty_z}\longrightarrow 0.
\]

Fix a compact interval $K_0\subset\R$. Because $m_{\triangle}$ is
continuous and strictly positive on $K_0$, we have
$\inf_{K_0}m_{\triangle}>0$, so
$\sqrt{m_{\triangle,n}}\to\sqrt{m_{\triangle}}$ uniformly on $K_0$.
Applying \eqref{eq:fisher} to $f_n$ gives
\[
 \int_{K_0}\bigl|(\sqrt{m_{\triangle,n}})'\bigr|^2\dd z
 =\frac14\int_{K_0}\frac{|m_{\triangle,n}'|^2}{m_{\triangle,n}}\dd z
 \le\frac{C_0}{4}\|f_n'\|_{L^2_z}^2.
\]
By weak compactness in $H^1(K_0)$ and weak lower semicontinuity of
the $L^2(K_0)$ norm, $\sqrt{m_{\triangle}}$ belongs to $H^1(K_0)$ and
satisfies
\[
 \int_{K_0}\bigl|(\sqrt{m_{\triangle}})'\bigr|^2\dd z
 \le\frac{C_0}{4}\|f'\|_{L^2_z}^2.
\]
Since $\sqrt{m_{\triangle}}$ is bounded on $K_0$, its square
$m_{\triangle}$ also belongs to $H^1(K_0)$ with
$|m_{\triangle}'|^2/m_{\triangle}=4|(\sqrt{m_{\triangle}})'|^2$ a.e.
Exhausting $\R$ by compact intervals $K_0$ proves both
$m_{\triangle}\in H^1_{\mathrm{loc}}(\R)$ and \eqref{eq:fisher}.
\end{proof}

\subsection{Logarithmic averaging}\label{subsec:log}
At a single level $\theta>0$, the slope $g_\theta'$ in
\eqref{eq:slope} can jump where $m<\theta=m_{\triangle}$, so $g_\theta'$
need not belong to $H^1(\R)$. We remove this jump by averaging
$g_\theta$ logarithmically in $\theta$.

Denote the right-hand side of \eqref{eq:slope} by $h_\theta(z)$,
which is jointly measurable in $(\theta,z)$ with $0\le h_\theta\le1$.
Since $\lim_{z\to-\infty}g_\theta(z)=0$, Lemma~\ref{lem:contact} gives
\begin{equation}\label{eq:gtheta_int}
 g_\theta(z)=\int_{-\infty}^z h_\theta(s)\dd s
 =\int_{-\infty}^z
  \left(\ind_{\{m_{\triangle}(s)>\theta\}}
        +\frac{m(s)}{\theta}\ind_{\{m_{\triangle}(s)\le\theta\}}\right)\dd s.
\end{equation}
Fix $0<\theta_0<\theta_1$ with $L:=\log(\theta_1/\theta_0)>1$, let
$\dd\mu(\theta):=\dd\theta/(L\theta)$ on $[\theta_0,\theta_1]$, and
set
\begin{equation}\label{eq:G}
 G(z):=\int_{\theta_0}^{\theta_1}g_\theta(z)\dd\mu(\theta)
      =\frac1L\int_{\theta_0}^{\theta_1}g_\theta(z)\frac{\dd\theta}{\theta}.
\end{equation}
Since $0\le g_\theta\le M/\theta\le M/\theta_0$ and
$0\le h_\theta\le1$ by Lemma~\ref{lem:contact}, integrating
\eqref{eq:gtheta_int} against the probability measure $\mu$ (see
\cite[Lemma~2.3]{Yang}) shows that $G$ is Lipschitz on $\R$ and its
derivative $h:=G'$ equals $\int_{\theta_0}^{\theta_1}h_\theta\dd\mu$
a.e., admitting the continuous representative
\begin{equation}\label{eq:hexplicit}
 h(z)=
 \begin{cases}
  \frac{m}{L}(\theta_0^{-1}-\theta_1^{-1}), &m_{\triangle}\le\theta_0,\\
  \frac1L\bigl(\log(m_{\triangle}/\theta_0)+m(m_{\triangle}^{-1}-\theta_1^{-1})\bigr),
   &\theta_0<m_{\triangle}<\theta_1,\\
  1, &m_{\triangle}\ge\theta_1.
 \end{cases}
\end{equation}
Moreover, by the same averaging argument,
\begin{equation}\label{eq:Gh_bounds}
 0\le G\le\frac{M}{\theta_0},\qquad
 0\le h\le1,\qquad
 h=1\quad\text{on }\{m\ge\theta_1\}.
\end{equation}
Unlike in the Schwartz setting of \cite{Yang}, $m_{\triangle}$ is no
longer globally Lipschitz here. The next lemma establishes the
$H^1\cap L^1$ regularity of $h$ and the derivative bounds needed for
weak testing in Section~\ref{sec:virial}.

\begin{lemma}\label{lem:log}
The continuous representative $h$ in \eqref{eq:hexplicit} belongs to
$H^1(\R)\cap L^1(\R)$ and satisfies
\begin{equation}\label{eq:hreg}
 \|h'\|_{L^2_z}
 \le\frac{\|m'\|_{L^2_z}+\sqrt{\theta_1 C_0}\,\|(\sqrt m)'\|_{L^2_z}}{L\theta_0}
\end{equation}
and
\begin{equation}\label{eq:error}
 \int_{\R}|h'm'|\dd z
 \le\frac{C_1}{L}\int_{\R}|(\sqrt m)'|^2\dd z,
\end{equation}
where $C_1=4+2\sqrt{C_0}$ is an absolute constant.
\end{lemma}

\begin{proof}
By Tonelli's theorem, \eqref{eq:gtheta_int}, and
$\lim_{z\to+\infty}g_\theta(z)=M/\theta$, we have
\[
 \int_{\R}h(z)\dd z
 =\int_{\theta_0}^{\theta_1}\!\int_{\R}h_\theta(z)\dd z\dd\mu(\theta)
 =\int_{\theta_0}^{\theta_1}\frac{M}{\theta}\dd\mu(\theta)
 =\frac{M}{L}(\theta_0^{-1}-\theta_1^{-1}),
\]
so $h\in L^1(\R)\cap L^\infty(\R)\subset L^2(\R)$.

To prove $h\in H^1(\R)$ and \eqref{eq:hreg}, set
$\tau:=\min\{\theta_1,\max\{m_{\triangle},\theta_0\}\}$, so that
$\theta_0\le\tau\le\theta_1$ and \eqref{eq:hexplicit} becomes
\begin{equation}\label{eq:htau}
 Lh=\log(\tau/\theta_0)+m(\tau^{-1}-\theta_1^{-1}).
\end{equation}
By Lemma~\ref{lem:fisher} and the boundedness of
$\{m_{\triangle}>\theta_0\}$, the function $\tau-\theta_0$ is
compactly supported and belongs to $H^1(\R)$. By the Sobolev chain
rule, $\tau'=\ind_{\{\theta_0<m_{\triangle}<\theta_1\}}m_{\triangle}'$
a.e., and \eqref{eq:fisher} yields
\[
 \|\tau'\|_{L^2_z}^2
 =\int_{\{\theta_0<m_{\triangle}<\theta_1\}}|m_{\triangle}'|^2\dd z
 \le\theta_1\int_{\R}\frac{|m_{\triangle}'|^2}{m_{\triangle}}\dd z
 \le\theta_1 C_0\|f'\|_{L^2_z}^2.
\]

Since $m\in H^1(\R)\cap L^\infty(\R)$ and
$\theta_0\le\tau\le\theta_1$, weak differentiation of \eqref{eq:htau}
gives $h\in H^1(\R)$ with
\[
 Lh'=\left(1-\frac{m}{\tau}\right)\frac{\tau'}{\tau}
     +(\tau^{-1}-\theta_1^{-1})m'
 \qquad\text{a.e.\ on }\R.
\]
Since $\tau'=0$ a.e.\ outside $\{\theta_0<m_{\triangle}<\theta_1\}$,
where $m\le m_{\triangle}=\tau$, we have $0\le 1-m/\tau\le1$ a.e.\
where $\tau'\ne0$, and $0\le\tau^{-1}-\theta_1^{-1}\le\theta_0^{-1}$
on $\R$. Taking $L^2_z$ norms gives
\[
 L\|h'\|_{L^2_z}
 \le\frac{\|\tau'\|_{L^2_z}+\|m'\|_{L^2_z}}{\theta_0}
 \le\frac{\sqrt{\theta_1 C_0}\,\|f'\|_{L^2_z}+\|m'\|_{L^2_z}}{\theta_0},
\]
which proves \eqref{eq:hreg}.

To prove \eqref{eq:error}, we bound $L|h'|$ pointwise on each region
of \eqref{eq:hexplicit}. On $\{\theta_0<m_{\triangle}<\theta_1\}$,
we have $\tau=m_{\triangle}\ge m$, so $0\le 1-m/\tau\le1$ and
$0\le\tau^{-1}-\theta_1^{-1}\le m_{\triangle}^{-1}$. On
$\{m_{\triangle}\le\theta_0\}$, we have $\tau'=0$ a.e.\ and
$0\le\tau^{-1}-\theta_1^{-1}\le\theta_0^{-1}\le m_{\triangle}^{-1}$.
On $\{m_{\triangle}\ge\theta_1\}$, we have $\tau=\theta_1$ and
$\tau'=0$ a.e., so $h'=0$ a.e. Combining all three regions yields
\[
 L|h'|\le\frac{|m'|+|m_{\triangle}'|}{m_{\triangle}}
 \qquad\text{a.e.\ on }\R.
\]
Multiplying by $|m'|$, integrating over $\R$, and applying
Cauchy--Schwarz, we obtain
\[
 L\int_{\R}|h'm'|\dd z
 \le\int_{\R}\frac{|m'|^2}{m_{\triangle}}\dd z
   +\left(\int_{\R}\frac{|m'|^2}{m_{\triangle}}\dd z\right)^{1/2}
    \left(\int_{\R}\frac{|m_{\triangle}'|^2}{m_{\triangle}}\dd z\right)^{1/2}.
\]
Since $m'=2ff'$ a.e.\ and $m=f^2\le m_{\triangle}$, we obtain
\[
 \frac{|m'|^2}{m_{\triangle}}=4\frac{m}{m_{\triangle}}|f'|^2\le 4|f'|^2
 \qquad\text{a.e.\ on }\R.
\]
Using Lemma~\ref{lem:fisher} for the last integral yields
\eqref{eq:error} with $C_1=4+2\sqrt{C_0}$.
\end{proof}

\section{Variational trapping and slice estimates}\label{sec:variational}

In this section we prove two preliminary bounds under \eqref{eq:range}
and \eqref{eq:hyp}. First, we obtain a negative virial bound below the
ground-state threshold. Second, we derive a Gagliardo--Nirenberg
estimate on transverse slices to control the nonlinear loss.
Throughout the rest of the paper, set
\[
 \nu:=\frac{d\alpha}{4}\in\left(1,\frac{d}{d-1}\right],\qquad
 \beta:=\frac{(d-1)\alpha}{4}\in\left(\frac{d-1}{d},1\right].
\]
The exponents satisfy
\[
 1+\frac{\alpha}{2}-\nu=\gamma(\nu-1)>0,\qquad
 \frac{2(1-\beta)}{\alpha}=\frac12-s_c,\qquad
 1+\gamma=\frac{1}{s_c}.
\]

\subsection{Variational bounds below the ground-state threshold}\label{subsec:trapping}
By Weinstein's sharp Gagliardo--Nirenberg inequality \cite{Weinstein},
every $v\in H^1(\R^d)$ satisfies
\begin{equation}\label{eq:gn}
 \|v\|_{L^{\alpha+2}_x}^{\alpha+2}
 \le C_{\mathrm{GN}}M(v)^{\gamma(\nu-1)}\|\nabla v\|_{L^2_x}^{2\nu},
\end{equation}
with equality at the ground state $Q$. Combining \eqref{eq:gn} with
the Pohozaev identity
$K(Q)=\|\nabla Q\|_{L^2_x}^2-\frac{2\nu}{\alpha+2}\|Q\|_{L^{\alpha+2}_x}^{\alpha+2}=0$
(see \cite{Caz,Weinstein}) yields
\begin{equation}\label{eq:pohozaev}
 \begin{gathered}
  M(Q)^\gamma E(Q)
  =\frac{\nu-1}{2\nu}M(Q)^\gamma\|\nabla Q\|_{L^2_x}^2>0,\\
  \frac{2\nu C_{\mathrm{GN}}}{\alpha+2}
  \bigl(M(Q)^\gamma\|\nabla Q\|_{L^2_x}^2\bigr)^{\nu-1}=1.
 \end{gathered}
\end{equation}

To quantify the gap below the threshold, introduce the normalized
energy curve
\begin{equation}\label{eq:Phi}
 \Phi(r):=\frac{\nu r-r^\nu}{\nu-1} \qquad(r\ge0).
\end{equation}
Since $\Phi(1)=1$, $\Phi'(r)=\nu(1-r^{\nu-1})/(\nu-1)<0$ on
$(1,\infty)$, and $\Phi(\nu^{1/(\nu-1)})=0$, each $\delta\in(0,1]$
determines a unique root $r_\delta>1$ of
\begin{equation}\label{eq:rdelta}
 \Phi(r_\delta)=1-\delta.
\end{equation}
In particular, for the three-dimensional cubic equation ($\nu=3/2$),
setting $r=\lambda^2$ gives the curve
$\Phi(\lambda^2)=3\lambda^2-2\lambda^3$ in \cite[Section~2]{HR}.

\begin{lemma}\label{lem:trapping}
Let $v\in H^1(\R^d)$ be nonzero with
$M(v)^\gamma E(v)<M(Q)^\gamma E(Q)$. Then $K(v)<0$ if and only if
\[
 M(v)^\gamma\|\nabla v\|_{L^2_x}^2>M(Q)^\gamma\|\nabla Q\|_{L^2_x}^2.
\]
Moreover, if $u\in C(I;H^1(\R^d))$ is a solution of \eqref{eq:nls}
satisfying \eqref{eq:hyp}, set
\begin{equation}\label{eq:trap_const}
 A:=M(u)^{-\gamma}M(Q)^\gamma\|\nabla Q\|_{L^2_x}^2,\qquad
 \eta:=r_\delta^{\nu-1}-1,
\end{equation}
where $\delta\in(0,1]$ is given by \eqref{eq:gap}. Then for all
$t\in I$,
\begin{equation}\label{eq:trap}
 \|\nabla u(t)\|_{L^2_x}^2\ge r_\delta A,\qquad
 K(u(t))\le-\eta\|\nabla u(t)\|_{L^2_x}^2.
\end{equation}
\end{lemma}

\begin{proof}
For nonzero $v\in H^1(\R^d)$, set
\[
 r:=\frac{M(v)^\gamma\|\nabla v\|_{L^2_x}^2}{M(Q)^\gamma\|\nabla Q\|_{L^2_x}^2},
 \qquad
 \xi:=\frac{M(v)^\gamma E(v)}{M(Q)^\gamma E(Q)}.
\]
By \eqref{eq:gn} and \eqref{eq:pohozaev},
\[
 \frac{M(v)^\gamma}{\alpha+2}\|v\|_{L^{\alpha+2}_x}^{\alpha+2}
 \le\frac{1}{2\nu}\bigl(M(Q)^\gamma\|\nabla Q\|_{L^2_x}^2\bigr)r^\nu.
\]
Substituting this bound into
$M(v)^\gamma E(v)=\frac12 M(v)^\gamma\|\nabla v\|_{L^2_x}^2-\frac{M(v)^\gamma}{\alpha+2}\|v\|_{L^{\alpha+2}_x}^{\alpha+2}$
and dividing by
$M(Q)^\gamma E(Q)=\frac{\nu-1}{2\nu}M(Q)^\gamma\|\nabla Q\|_{L^2_x}^2$
from \eqref{eq:pohozaev} gives
\begin{equation}\label{eq:energy_curve}
 \xi\ge\Phi(r).
\end{equation}
Also, directly from the definitions of $E(v)$ and $K(v)$, we have
\begin{equation}\label{eq:Kenergy}
 K(v)=2\nu E(v)-(\nu-1)\|\nabla v\|_{L^2_x}^2,\qquad
 -\frac{K(v)}{\|\nabla v\|_{L^2_x}^2}
 =(\nu-1)\left(1-\frac{\xi}{r}\right).
\end{equation}

From the discussion above, it suffices to show that $K(v)<0$ if and
only if $r>1$ whenever $\xi<1$. If $r>1$, then \eqref{eq:Kenergy}
together with $\xi<1<r$ immediately gives $K(v)<0$. Conversely, suppose $K(v)<0$.
By \eqref{eq:energy_curve} and $\xi<1=\Phi(1)$, we have $r\ne1$. If
$r<1$, then \eqref{eq:gn} and \eqref{eq:pohozaev} imply
$K(v)\ge(1-r^{\nu-1})\|\nabla v\|_{L^2_x}^2>0$, a contradiction.
Hence $r>1$.

Now let $u$ satisfy \eqref{eq:hyp}, and set
$r(t):=\|\nabla u(t)\|_{L^2_x}^2/A$. By conservation of mass
and energy, we have $\xi\le 1-\delta<1$, so \eqref{eq:energy_curve}
yields
\[
 \Phi(r(t))\le\xi<1=\Phi(1)
 \qquad\text{for all }t\in I.
\]
In particular, $r(t)\ne1$ on $I$. Since $t\mapsto r(t)$ is continuous
on $I$ and $r(0)>1$, it follows that $r(t)>1$ for all $t\in I$.
Because $\Phi(r(t))\le 1-\delta=\Phi(r_\delta)$ and $\Phi$ is
strictly decreasing on $[1,\infty)$, we deduce that $r(t)\ge r_\delta$
for all $t\in I$, which proves the first inequality in
\eqref{eq:trap}. Substituting $\xi\le 1-\delta$ (with $1-\delta\ge0$)
and $r(t)\ge r_\delta$ into \eqref{eq:Kenergy}, and using
\eqref{eq:rdelta}, we obtain
\[
 -\frac{K(u(t))}{\|\nabla u(t)\|_{L^2_x}^2}
 \ge(\nu-1)\left(1-\frac{1-\delta}{r_\delta}\right)
 =r_\delta^{\nu-1}-1=\eta,
\]
which proves the second inequality in \eqref{eq:trap}. (When
$E(u_0)\le0$, this gives $\delta=1$, $r_1=\nu^{1/(\nu-1)}$, and
$\eta=\nu-1$.)
\end{proof}

\subsection{Transverse-slice estimates}\label{subsec:slice}
Fix $k\in\{1,\dots,d\}$, write $x=(z,y)\in\R\times\R^{d-1}$ with
$z=x_k$, and define for $v\in H^1(\R^d)$ the marginal mass density
$m$ and the marginal nonlinear density $b$ by
\[
 m(z):=\int_{\R^{d-1}}|v(z,y)|^2\dd y,\qquad
 b(z):=\int_{\R^{d-1}}|v(z,y)|^{\alpha+2}\dd y.
\]
We now bound the nonlinear integral over slices of small mass density.

\begin{lemma}\label{lem:slice}
There exists a constant $C_{\mathrm{sl}}>0$, depending only on $d$
and $\alpha$, such that for every $v\in H^1(\R^d)$ and a.e.\
$z\in\R$,
\begin{equation}\label{eq:pointwise_slice}
 b(z)\le C_{\mathrm{sl}}\,m(z)^{1+\alpha/2-\beta}
         \left(\int_{\R^{d-1}}|\nabla_y v(z,y)|^2\dd y\right)^\beta.
\end{equation}
Consequently, for every $\theta>0$,
\begin{equation}\label{eq:low_slice}
 \int_{\{m\le\theta\}}b(z)\dd z
 \le C_{\mathrm{sl}}\theta^{\alpha/2}
     M(v)^{1-\beta}\|\nabla_y v\|_{L^2_x}^{2\beta}.
\end{equation}
\end{lemma}

\begin{proof}
Set $n:=d-1\ge1$. By Fubini's theorem, $v(z,\cdot)\in H^1(\R^n)$ for
a.e.\ $z\in\R$. Under \eqref{eq:range}, we have
$\alpha\le 4/n<4/(n-2)$ when $n\ge3$, while $\alpha+2<\infty$ when
$n=1,2$. The $n$-dimensional Gagliardo--Nirenberg inequality
therefore gives a constant $C_{\mathrm{sl}}=C_{\mathrm{sl}}(d,\alpha)>0$
such that, for a.e.\ $z\in\R$,
\[
 \|v(z,\cdot)\|_{L^{\alpha+2}_y}^{\alpha+2}
 \le C_{\mathrm{sl}}\|v(z,\cdot)\|_{L^2_y}^{\alpha+2-n\alpha/2}
     \|\nabla_y v(z,\cdot)\|_{L^2_y}^{n\alpha/2},
\]
which gives \eqref{eq:pointwise_slice} since $n\alpha/2=2\beta$
and $\alpha+2-n\alpha/2=2(1+\alpha/2-\beta)$.

Since $1+\alpha/2-\beta=\alpha/2+(1-\beta)$ and $1-\beta\ge0$ on
$\{m\le\theta\}$, estimate \eqref{eq:pointwise_slice} yields
\[
 b(z)\le C_{\mathrm{sl}}\theta^{\alpha/2}m(z)^{1-\beta}
         \left(\int_{\R^{d-1}}|\nabla_y v(z,y)|^2\dd y\right)^\beta.
\]
Integrating over $\{m\le\theta\}$ via H\"older's inequality with
exponents $1/(1-\beta)$ and $1/\beta$ for $0<\beta<1$, or directly
when $\beta=1$, proves \eqref{eq:low_slice}.
\end{proof}

\begin{remark}\label{rem:beyond}
The slice estimate \eqref{eq:low_slice} in Lemma~\ref{lem:slice}
explains why our result is restricted to $s_c\le 1/2$ (equivalently,
$\alpha\le 4/(d-1)$ or $\beta\le1$). To close the virial inequality,
we need to bound the nonlinear integral on $\{m\le\theta\}$ by a
multiple of $\|\nabla v\|_{L^2_x}^2$, and this bound is sharp at
$\beta=1$. Indeed, if $\alpha>4/(d-1)$ (so $\beta>1$), take nonzero
$\phi\in C_c^\infty(\R)$ and $\psi\in C_c^\infty(\R^{d-1})$ and set
\[
 v_\lambda(z,y):=\phi(z)\lambda^{(d-1)/2}\psi(\lambda y)
 \qquad(\lambda>0).
\]
Then the marginal mass density $m(z)=|\phi(z)|^2\|\psi\|_{L^2_y}^2$
is independent of $\lambda$, and after rescaling $\phi$ by a fixed
constant we have $m\le\theta$ everywhere. However,
\[
 \begin{aligned}
  \|\nabla v_\lambda\|_{L^2_x}^2
   &=\|\phi'\|_{L^2_z}^2\|\psi\|_{L^2_y}^2
     +\lambda^2\|\phi\|_{L^2_z}^2\|\nabla_y\psi\|_{L^2_y}^2,\\
  \|v_\lambda\|_{L^{\alpha+2}_x}^{\alpha+2}
   &=\lambda^{2\beta}\|\phi\|_{L^{\alpha+2}_z}^{\alpha+2}
     \|\psi\|_{L^{\alpha+2}_y}^{\alpha+2}.
 \end{aligned}
\]
Since $\beta>1$, the ratio
$\|v_\lambda\|_{L^{\alpha+2}_x}^{\alpha+2}/\|\nabla v_\lambda\|_{L^2_x}^2$
tends to $\infty$ as $\lambda\to\infty$ at fixed mass. Thus, when
$s_c>1/2$, smallness of $m$ cannot bound
$\|v\|_{L^{\alpha+2}_x}^{\alpha+2}$ linearly by
$\|\nabla v\|_{L^2_x}^2$. To treat the remaining energy-subcritical
regime $1/2<s_c<1$, one must handle transverse concentration beyond
one-dimensional marginal densities. One possible approach is to
construct a multidimensional mass-adaptive virial multiplier that controls
both the nonlinear loss and the time-derivative term, but this
requires further investigation.
\end{remark}

\begin{remark}
Although Theorem~\ref{thm:main} is stated for $d\ge2$ (where
transverse variables are present), the same argument also applies in
dimension $d=1$ for all mass-supercritical powers $\alpha>4$, where
$s_c=1/2-2/\alpha\in(0,1/2)$ and $\nu=\alpha/4>1$. Indeed,
Lemma~\ref{lem:trapping} remains valid for every $\nu>1$, and in one
dimension there are no transverse coordinates: $m(x,t)=|u(x,t)|^2$
directly satisfies
\[
 \int_{\{m\le\theta_1\}}|u(x,t)|^{\alpha+2}\dd x
 \le\theta_1^{\alpha/2}M(u)
 \le\frac{\theta_1^{\alpha/2}M(u)}{A}\|\partial_x u(t)\|_{L^2_x}^2
\]
(corresponding to $\beta=0$ and $C_{\mathrm{sl}}=1$), without
requiring Lemma~\ref{lem:slice} or the transverse cutoff in
Section~\ref{sec:virial}; moreover,
$H^1(\R)\hookrightarrow L^\infty(\R)$ directly yields
$|u|^{\alpha+2}\in C(I;L^1(\R))$. Choosing $\theta_1>0$ so that
$\frac{\alpha}{\alpha+2}\theta_1^{\alpha/2}M(u)/A=\eta/2$ (as in
Proposition~\ref{prop:virial}), the one-dimensional projection--averaging argument yields finite-time
blowup in both time directions together with the same scaling bound
$T_*+T^*\le C_\delta M(u)^{1/s_c}$.
\end{remark}

\section{Directional virial identity in the energy space}\label{sec:virial}

We now apply the one-dimensional multiplier of
Section~\ref{sec:multiplier} to a nonzero solution
$u\in C(I;H^1(\R^d))$ of \eqref{eq:nls}. Fix a coordinate index
$k\in\{1,\dots,d\}$, write $x=(z,y)\in\R\times\R^{d-1}$ with $z=x_k$,
and consider the marginal mass and momentum densities
\begin{equation}\label{eq:mp}
 \begin{aligned}
  m(z,t)&:=\int_{\R^{d-1}}|u(z,y,t)|^2\dd y,\\
  p(z,t)&:=\im\int_{\R^{d-1}}\bar u(z,y,t)\,\partial_z u(z,y,t)\dd y.
 \end{aligned}
\end{equation}

\subsection{Marginal regularity and time dependence}\label{subsec:time}
We begin by recording the regularity and continuity of the marginal
densities for general $H^1(\R^d)$ functions. For $v\in H^1(\R^d)$,
define
\[
 \begin{gathered}
  V(z):=v(z,\cdot)\in L^2(\R^{d-1}),\qquad
  m(z):=\|V(z)\|_{L^2_y}^2,\qquad
  f(z):=\sqrt{m(z)},\\
  p(z):=\im\ip{V(z)}{\partial_z v(z,\cdot)}_{L^2_y},
 \end{gathered}
\]
where $\ip{w_1}{w_2}_{L^2_y}:=\int_{\R^{d-1}}\bar w_1(y)w_2(y)\dd y$.

\begin{lemma}\label{lem:marginal}
For every $v\in H^1(\R^d)$, we have
$V\in H^1(\R;L^2(\R^{d-1}))$, $f\in H^1(\R)$, and
$m\in H^1(\R)\cap W^{1,1}(\R)\cap C_0(\R)$, with
\begin{equation}\label{eq:marginal_bounds}
 \begin{aligned}
  \|f'\|_{L^2_z}^2&\le\|\partial_k v\|_{L^2_x}^2, &
  \|m\|_{L^\infty_z}&\le M(v)^{1/2}\|\partial_k v\|_{L^2_x},\\
  \|p\|_{L^1_z}&\le M(v)^{1/2}\|\partial_k v\|_{L^2_x}, &
  \|p\|_{L^2_z}&\le M(v)^{1/4}\|\partial_k v\|_{L^2_x}^{3/2},\\
  \|m'\|_{L^1_z}&\le 2M(v)^{1/2}\|\partial_k v\|_{L^2_x}, &
  \|m'\|_{L^2_z}&\le 2M(v)^{1/4}\|\partial_k v\|_{L^2_x}^{3/2}.
 \end{aligned}
\end{equation}
Moreover, if $v_n\to v$ in $H^1(\R^d)$, then
\begin{equation}\label{eq:marginal_conv}
 \begin{gathered}
  f_n\longrightarrow f\quad\text{in }H^1(\R),\qquad
  m_n\longrightarrow m\quad\text{in }H^1(\R)\cap W^{1,1}(\R)\cap C_0(\R),\\
  p_n\longrightarrow p\quad\text{in }L^1(\R)\cap L^2(\R).
 \end{gathered}
\end{equation}
\end{lemma}

\begin{proof}
By Fubini's theorem, $V\in H^1(\R;L^2(\R^{d-1}))$ with weak
derivative $V'(z)=\partial_z v(z,\cdot)$ and
$\|V'\|_{L^2_z L^2_y}=\|\partial_k v\|_{L^2_x}$. For any $z_1<z_2$,
the reverse triangle inequality in $L^2(\R^{d-1})$ gives
\[
 |f(z_2)-f(z_1)|
 \le\|V(z_2)-V(z_1)\|_{L^2_y}
 \le\int_{z_1}^{z_2}\|V'(s)\|_{L^2_y}\dd s.
\]
Hence $f$ is locally absolutely continuous with
$|f'|\le\|V'\|_{L^2_y}$ a.e. Since $\|f\|_{L^2_z}^2=M(v)$, this gives
$f\in H^1(\R)$ and $\|f'\|_{L^2_z}^2\le\|\partial_k v\|_{L^2_x}^2$.

Since $f\in H^1(\R)\hookrightarrow C_0(\R)$, we have
$m=f^2\in C_0(\R)$ with weak derivative $m'=2ff'\in L^1(\R)$. In
particular, $\lim_{s\to\pm\infty}m(s)=0$, so the fundamental theorem
of calculus gives
\[
 m(z)=\int_{-\infty}^z 2f(s)f'(s)\dd s
 \qquad\text{and}\qquad
 m(z)=-\int_z^{+\infty}2f(s)f'(s)\dd s
\]
for every $z\in\R$. Averaging these two identities and applying the
triangle inequality and Cauchy--Schwarz, we obtain
\[
 \begin{aligned}
  m(z)
  &=\frac12\left(\int_{-\infty}^z 2ff'\dd s
                 -\int_z^{+\infty}2ff'\dd s\right)\\
  &\le\int_{\R}|ff'|\dd s
   \le\|f\|_{L^2_z}\|f'\|_{L^2_z}
   \le M(v)^{1/2}\|\partial_k v\|_{L^2_x}.
 \end{aligned}
\]
Taking the supremum over $z\in\R$ gives the bound on
$\|m\|_{L^\infty_z}$ in \eqref{eq:marginal_bounds}. Using $m'=2ff'$
and $|p|\le f\|V'\|_{L^2_y}$, H\"older's inequality with
$\|f\|_{L^2_z}=M(v)^{1/2}$ and
$\|f\|_{L^\infty_z}=\|m\|_{L^\infty_z}^{1/2}$ yields all remaining
estimates in \eqref{eq:marginal_bounds}, and in particular
$m\in H^1(\R)\cap W^{1,1}(\R)\cap C_0(\R)$.

Suppose next that $v_n\to v$ in $H^1(\R^d)$, so $V_n\to V$ in
$H^1(\R;L^2(\R^{d-1}))$ and hence uniformly on $\R$. By the reverse
triangle inequality in $L^2(\R^{d-1})$, we have
$|f_n(z)-f(z)|\le\|V_n(z)-V(z)\|_{L^2_y}$ for every $z\in\R$, so
squaring and integrating in $z$ yields
$\|f_n-f\|_{L^2_z}\le\|V_n-V\|_{L^2_z L^2_y}\to0$.

To show that $f_n'\to f'$ in $L^2(\R)$, define for each
$w_1\in L^2(\R^{d-1})$ the real-linear functional
\[
 S(w_1)w_2:=
 \begin{cases}
  \re\ip{w_1}{w_2}_{L^2_y}/\|w_1\|_{L^2_y}, &w_1\ne0,\\
  0, &w_1=0,
 \end{cases}
\]
which satisfies $\|S(w_1)\|\le1$. On the open set
$\{f>0\}=\{V\ne0\}$, differentiating $f^2=\ip{V}{V}_{L^2_y}$ yields
$2ff'=2\re\ip{V}{V'}_{L^2_y}$ a.e., and hence $f'=S(V)V'$ a.e.\ on
$\{f>0\}$. On the zero set $\{f=0\}=\{V=0\}$, Stampacchia's lemma
gives $f'=0=S(V)V'$ a.e. Combining the two sets shows that
$f'=S(V)V'$ a.e.\ on $\R$.

Next, choose a countable orthonormal basis $\{e_j\}_{j=1}^\infty$ of
$L^2(\R^{d-1})$. Applying Stampacchia's lemma to the real and
imaginary parts of each scalar $H^1(\R)$ function
$\ip{V}{e_j}_{L^2_y}$ gives $\ip{V'}{e_j}_{L^2_y}=0$ a.e.\ on
$\{V=0\}$ for all $j$, so $V'=0$ a.e.\ on $\{V=0\}$. Since
$V_n\to V$ uniformly on $\R$, it follows that
$(S(V_n)-S(V))V'\to0$ pointwise at every $z$ where $V(z)\ne0$ and
trivially whenever $V'(z)=0$, hence a.e.\ on $\R$. Because
$|(S(V_n)-S(V))V'|\le 2\|V'\|_{L^2_y}\in L^2(\R)$, dominated
convergence gives $\|(S(V_n)-S(V))V'\|_{L^2_z}\to0$, and thus
\[
 \begin{aligned}
  \|f_n'-f'\|_{L^2_z}
  &\le\|S(V_n)(V_n'-V')\|_{L^2_z}+\|(S(V_n)-S(V))V'\|_{L^2_z}\\
  &\le\|V_n'-V'\|_{L^2_z L^2_y}+\|(S(V_n)-S(V))V'\|_{L^2_z}
   \longrightarrow 0.
 \end{aligned}
\]

Therefore $f_n\to f$ in $H^1(\R)$ and hence also in $C_0(\R)$, while
$V_n\to V$ in $H^1(\R;L^2(\R^{d-1}))$ and uniformly in
$L^2(\R^{d-1})$. Consider the identities
\[
 \begin{gathered}
  m_n-m=(f_n-f)(f_n+f),\qquad
  m_n'-m'=2(f_n-f)f_n'+2f(f_n'-f'),\\
  p_n-p=\im\ip{V_n-V}{V_n'}_{L^2_y}+\im\ip{V}{V_n'-V'}_{L^2_y}.
 \end{gathered}
\]
From the first identity, $f_n\to f$ in $L^2(\R)\cap C_0(\R)$ implies
that $m_n\to m$ in $L^1(\R)\cap L^2(\R)\cap C_0(\R)$. For $m_n'-m'$,
applying H\"older's inequality in $z$ with exponents $(2,2)$ and
$(\infty,2)$ to each term gives $m_n'\to m'$ in $L^1(\R)$ and in
$L^2(\R)$, respectively. Hence
$m_n\to m$ in $H^1(\R)\cap W^{1,1}(\R)\cap C_0(\R)$.

Finally, since
$|p_n-p|\le\|V_n-V\|_{L^2_y}\|V_n'\|_{L^2_y}+\|V\|_{L^2_y}\|V_n'-V'\|_{L^2_y}$,
applying H\"older's inequality in $z$ with the same exponent pairs
$(2,2)$ and $(\infty,2)$ shows that $p_n\to p$ in
$L^1(\R)\cap L^2(\R)$.
\end{proof}

We next derive the continuity equation for the marginal mass and
deduce that, for all $t\in I$, the cumulative mass
$F(z,t):=\int_{-\infty}^z m(s,t)\dd s$ belongs to the same
time-independent affine $L^2(\R)$ space.

\begin{lemma}\label{lem:continuity}
Let $u\in C(I;H^1(\R^d))$ solve \eqref{eq:nls}. Then
\begin{equation}\label{eq:continuity_dist}
 \partial_t m+2\partial_z p=0,\qquad
 \partial_t F=-2p
 \qquad\text{in }\mathcal D'(I\times\R).
\end{equation}
Moreover, for any fixed $t_0\in I$, writing $F(t):=F(\cdot,t)$ and
$p(t):=p(\cdot,t)$, we have $F(t)-F(t_0)\in C^1(I;L^2(\R))$ with
\begin{equation}\label{eq:continuity}
 F(t)-F(t_0)=-2\int_{t_0}^t p(\tau)\dd\tau
 \qquad\text{in }L^2(\R).
\end{equation}
In particular, for all $s,t\in I$ with $s<t$,
\begin{equation}\label{eq:Fdiff}
 \|F(t)-F(s)\|_{L^2_z}
 \le 2M(u)^{1/4}\int_s^t\|\partial_k u(\tau)\|_{L^2_x}^{3/2}\dd\tau.
\end{equation}
\end{lemma}

\begin{proof}
Fix a compact subinterval $I_0\subset I$, take a nonnegative
mollifier $\rho\in C_c^\infty(\R^d)$ of unit integral, and set
$\rho_\varepsilon(x):=\varepsilon^{-d}\rho(x/\varepsilon)$,
$u_\varepsilon:=\rho_\varepsilon*u$, and $N(w):=|w|^\alpha w$.

Write
$r_0:=\alpha+2$ and $r_0':=r_0/(r_0-1)$. Since
$H^1(\R^d)\hookrightarrow L^{r_0}(\R^d)$ and
$N:L^{r_0}(\R^d)\to L^{r_0'}(\R^d)$ is continuous, the sets $u(I_0)$
and $N(u(I_0))$ are compact in $L^{r_0}(\R^d)$ and $L^{r_0'}(\R^d)$. Hence
$u_\varepsilon\to u$ in $C(I_0;H^1(\R^d)\cap L^{r_0}(\R^d))$ and
\begin{equation}\label{eq:commutator}
 R_\varepsilon:=\rho_\varepsilon*N(u)-N(u_\varepsilon)\longrightarrow0
 \qquad\text{in }C(I_0;L^{r_0'}(\R^d))
\end{equation}
as $\varepsilon\downarrow0$.

Convolving \eqref{eq:nls} with $\rho_\varepsilon$ gives
$u_\varepsilon\in C^1(I_0;H^\ell(\R^d))$ for every $\ell\ge1$ and
\begin{equation}\label{eq:moll_nls}
 i\partial_t u_\varepsilon+\Delta u_\varepsilon+N(u_\varepsilon)
 =-R_\varepsilon.
\end{equation}
Multiplying \eqref{eq:moll_nls} by $2\bar u_\varepsilon$ and taking
imaginary parts yields
\[
\partial_t(|u_\varepsilon|^2)+2\nabla\cdot\im(\bar u_\varepsilon\nabla u_\varepsilon)
=-2\im(\bar u_\varepsilon R_\varepsilon).
\]
 By H\"older's inequality
and \eqref{eq:commutator},
\[
 \|u_\varepsilon R_\varepsilon\|_{L^1(I_0\times\R^d)}
 \le|I_0|\|u_\varepsilon\|_{L^\infty_t(I_0;L^{r_0}_x)}
     \|R_\varepsilon\|_{L^\infty_t(I_0;L^{r_0'}_x)}\longrightarrow0,
\]
so letting $\varepsilon\downarrow0$ gives the local continuity
equation
\begin{equation}\label{eq:local_cont}
 \partial_t(|u|^2)+2\nabla\cdot\im(\bar u\nabla u)=0
 \qquad\text{in }\mathcal D'(I\times\R^d).
\end{equation}

To integrate \eqref{eq:local_cont} over $y\in\R^{d-1}$, fix
$\varphi\in C_c^\infty(I\times\R)$ supported in time inside $I_0$,
choose $\chi\in C_c^\infty(\R^{d-1})$ equal to $1$ on $\{|y|\le1\}$,
and set $\chi_R(y):=\chi(y/R)$. Testing \eqref{eq:local_cont}
against $\varphi(z,t)\chi_R(y)$, we obtain
\[
 \begin{aligned}
  &\int_{I_0}\!\int_{\R^d}|u|^2\chi_R\,\partial_t\varphi\dd x\dd t
   +2\int_{I_0}\!\int_{\R^d}
      \im(\bar u\,\partial_z u)\chi_R\,\partial_z\varphi\dd x\dd t\\
  &\qquad=-2\int_{I_0}\!\int_{\R^d}
            \varphi\,\nabla_y\chi_R\cdot\im(\bar u\nabla_y u)\dd x\dd t.
 \end{aligned}
\]
Since $|\nabla_y\chi_R|\le C R^{-1}$, Cauchy--Schwarz bounds the right-hand side by
$C_\varphi R^{-1}\int_{I_0}M(u)^{1/2}\|\nabla u(t)\|_{L^2_x}\dd t$,
which tends to $0$ as $R\to\infty$. On the left-hand side,
$\chi_R(y)\to1$ pointwise with uniform bound $\|\chi\|_{L^\infty_y}$,
while $|u|^2$ and $|\bar u\,\partial_z u|$ lie in
$L^1(I_0\times\R^d)$. Letting $R\to\infty$ by dominated convergence
and integrating in $y$ yields
\[
 \int_{I_0}\!\int_{\R}\bigl(m\,\partial_t\varphi+2p\,\partial_z\varphi\bigr)\dd z\dd t=0,
\]
that is, $\partial_t m+2\partial_z p=0$ in $\mathcal D'(I\times\R)$.

Since $\partial_z F=m$, we have
$\partial_z(\partial_t F+2p)=0$ in $\mathcal D'(I\times\R)$. Hence
$\partial_t F+2p$ is independent of $z$: there exists a distribution
$c\in\mathcal D'(I)$ such that
\[
 \langle\partial_t F+2p,\psi(t)\phi(z)\rangle
 =\langle c,\psi\rangle\int_{\R}\phi(z)\dd z
\]
for all $\psi\in C_c^\infty(I)$ and $\phi\in C_c^\infty(\R)$. Fix
$\psi\in C_c^\infty(I_0^\circ)$, pick $\zeta\in C_c^\infty(\R)$ with
$\int_{\R}\zeta\dd z=1$, and set $\zeta_R(z):=\zeta(z+R)$. Testing
$\partial_t F+2p$ against $\psi(t)\zeta_R(z)$ and using
$\int_{\R}\zeta_R\dd z=1$ gives
\[
 \langle c,\psi\rangle
 =-\int_{I_0}\psi'(t)\!\int_{\R}F(z,t)\zeta_R(z)\dd z\dd t
  +2\int_{I_0}\psi(t)\!\int_{\R}p(z,t)\zeta_R(z)\dd z\dd t.
\]
Choose $R_0>0$ such that $\supp\zeta\subset[-R_0,R_0]$; then
$\supp\zeta_R\subset(-\infty,R_0-R]$ shifts to $-\infty$ as
$R\to\infty$. By \eqref{eq:marginal_conv}, the sets $m(I_0)$ and
$p(I_0)$ are compact in $L^1(\R)$, so both
$\sup_{t\in I_0}\int_{-\infty}^{R_0-R}m(s,t)\dd s$ and
$\sup_{t\in I_0}\int_{-\infty}^{R_0-R}|p(z,t)|\dd z$ vanish as
$R\to\infty$. Since $0\le F(z,t)\le\int_{-\infty}^{R_0-R}m(s,t)\dd s$
on $\supp\zeta_R$, while $\|\zeta_R\|_{L^1_z}=\|\zeta\|_{L^1_z}$ and
$\|\zeta_R\|_{L^\infty_z}=\|\zeta\|_{L^\infty_z}$, letting
$R\to\infty$ gives $\langle c,\psi\rangle=0$, proving
\eqref{eq:continuity_dist}.

Finally, for fixed $t_0\in I$, set
$W(t):=F(t)-F(t_0)+2\int_{t_0}^t p(\tau)\dd\tau$. By
Lemma~\ref{lem:marginal}, $-2\int_{t_0}^t p(\tau)\dd\tau$ belongs to
$C^1(I;L^2(\R))$ with derivative $-2p$, while
$|F(z,t)-F(z,s)|\le\|m(t)-m(s)\|_{L^1_z}$ gives
$F\in C(I;L^\infty(\R))$. Since $\partial_t W=0$ in
$\mathcal D'(I\times\R)$ by \eqref{eq:continuity_dist} and
$W(t_0)=0$, we have $W\equiv0$, proving \eqref{eq:continuity}.
Estimate \eqref{eq:Fdiff} then follows from \eqref{eq:marginal_bounds}.
\end{proof}

Fix $t_0\in I$ and levels $0<\theta_0<\theta_1$ with
$L=\log(\theta_1/\theta_0)>1$. By Lemma~\ref{lem:marginal} and mass
conservation, at each $t\in I$ the density $m(\cdot,t)$ satisfies
the assumptions of Section~\ref{sec:multiplier} with total mass
$M(u)>0$. Moreover, \eqref{eq:continuity} gives
$F(t)-F(t_0)\in L^2(\R;\R)$ for all $t\in I$. Hence, for each
$\theta\in[\theta_0,\theta_1]$, the affine space
$F(t)/\theta+L^2(\R;\R)$ and the convex set $\mathcal C_\theta$ from
Subsection~\ref{subsec:proj} are independent of $t$, and are given by
\[
 \mathcal H_\theta=F(t_0)/\theta+L^2(\R;\R),\qquad
 \mathcal C_\theta=\{w\in\mathcal H_\theta:\ w'\le1
                    \text{ in }\mathcal D'(\R)\}.
\]
Applying Section~\ref{sec:multiplier} at each $t\in I$ yields the
projections $g_\theta(z,t)\in\mathcal C_\theta$ and the averaged
multiplier $G(z,t)$ with slope $h=\partial_z G$. In particular,
combining \eqref{eq:error} with \eqref{eq:marginal_bounds} gives
\begin{equation}\label{eq:spatial_err}
 \int_{\R}|\partial_z h\,\partial_z m|\dd z
 \le\frac{C_1}{L}\|\partial_k u(t)\|_{L^2_x}^2,
\end{equation}
which will be used to control the derivative error term in the
directional virial identity \eqref{eq:jk}.

\begin{lemma}\label{lem:time}
The averaged multiplier $G(z,t)$ constructed from \eqref{eq:mp}
satisfies $G(t)-G(t_0)\in W^{1,\infty}_{\mathrm{loc}}(I;L^2(\R))$, where
$G(t):=G(\cdot,t)$, and for a.e.\ $t\in I$,
\begin{equation}\label{eq:good}
 \int_{\R}G_t(z,t)p(z,t)\dd z
 \le-\frac{\theta_0}{2}\|G_t(t)\|_{L^2_z}^2\le0.
\end{equation}
\end{lemma}

\begin{proof}
Fix $s,t\in I$, and write $g_\theta(t):=g_\theta(\cdot,t)$. Both
$g_\theta(s)$ and $g_\theta(t)$ belong to the fixed convex set
$\mathcal C_\theta$. Applying \eqref{eq:var} at time $t$ with
$v=g_\theta(s)$ and at time $s$ with $v=g_\theta(t)$, adding the two
inequalities, and multiplying by $\theta$ gives
\begin{equation}\label{eq:mono_theta}
 \ip{g_\theta(t)-g_\theta(s)}{F(t)-F(s)}_{L^2_z}
 \ge\theta\|g_\theta(t)-g_\theta(s)\|_{L^2_z}^2.
\end{equation}
In particular,
$\|g_\theta(t)-g_\theta(s)\|_{L^2_z}\le\theta^{-1}\|F(t)-F(s)\|_{L^2_z}$.
Since $g_\theta(z,t)-g_\theta(z,s)$ is jointly measurable in
$(\theta,z)$ by \eqref{eq:gtheta_int}, this bound justifies Fubini's
theorem, while Cauchy--Schwarz in $\theta$ and Tonelli's theorem give
\[
 \begin{aligned}
  \ip{G(t)-G(s)}{F(t)-F(s)}_{L^2_z}
   &=\int_{\theta_0}^{\theta_1}
     \ip{g_\theta(t)-g_\theta(s)}{F(t)-F(s)}_{L^2_z}\dd\mu(\theta),\\
  \|G(t)-G(s)\|_{L^2_z}^2
   &\le\int_{\theta_0}^{\theta_1}\|g_\theta(t)-g_\theta(s)\|_{L^2_z}^2\dd\mu(\theta).
 \end{aligned}
\]
Averaging \eqref{eq:mono_theta} with respect to $\mu$ and using
$\theta\ge\theta_0$ therefore yields
\begin{equation}\label{eq:mono_G}
 \ip{G(t)-G(s)}{F(t)-F(s)}_{L^2_z}
 \ge\theta_0\|G(t)-G(s)\|_{L^2_z}^2.
\end{equation}
In particular, Cauchy--Schwarz gives
$\|G(t)-G(s)\|_{L^2_z}\le\theta_0^{-1}\|F(t)-F(s)\|_{L^2_z}$.

By Lemma~\ref{lem:continuity} and \eqref{eq:Fdiff}, $F(t)-F(t_0)$ is a
$C^1$ curve in $L^2(\R)$ with derivative $\partial_t F=-2p$. Thus
$G(t)-G(t_0)$ belongs to $W^{1,\infty}_{\mathrm{loc}}(I;L^2(\R))$, and
is strongly differentiable in $L^2(\R)$ for a.e.\ $t\in I$. Dividing
\eqref{eq:mono_G} by $(t-s)^2$ and letting $s\to t$ yields
$\ip{G_t(t)}{-2p(t)}_{L^2_z}\ge\theta_0\|G_t(t)\|_{L^2_z}^2$, which
is \eqref{eq:good}.
\end{proof}

For later use in Subsection~\ref{subsec:jk}, we now record the
spacetime regularity of $G$, $h$, $\partial_z m$, and $p$ on any
compact subinterval $I_0\subset I$. 
By \eqref{eq:marginal_conv} and
$u\in C(I;H^1(\R^d))$, we have $m\in C(I;C_0(\R))$. Since
$m_{\triangle}(\cdot,t)\in C_0(\R)$ for each $t\in I$ and
\eqref{eq:triangular} gives
$\|m_{\triangle}(t)-m_{\triangle}(s)\|_{L^\infty_z}
\le\|m(t)-m(s)\|_{L^\infty_z}\to0$ as $s\to t$, we also have
$m_{\triangle}\in C(I;C_0(\R))$. Hence both $m(z,t)$ and
$m_{\triangle}(z,t)$ are jointly continuous on $\R\times I$. By
\eqref{eq:hexplicit}, $h(z,t)$ is also jointly continuous on
$\R\times I$, and therefore $\partial_z h$ is jointly measurable on
$\R\times I$. Combining \eqref{eq:Gh_bounds},
\eqref{eq:hreg}, and Lemmas~\ref{lem:log}, \ref{lem:marginal},
and~\ref{lem:time} gives
\begin{equation}\label{eq:Greg}
 \begin{gathered}
  G\in L^\infty(\R\times I_0),\qquad
  G_t\in L^\infty(I_0;L^2(\R)),\\
  h=\partial_z G\in L^\infty(I_0;H^1(\R)\cap L^1(\R)),\qquad
  0\le h\le1,\\
  \partial_z m,\ p\in C(I_0;L^1(\R)\cap L^2(\R)).
 \end{gathered}
\end{equation}

\subsection{The weak marginal momentum law and virial inequalities}\label{subsec:jk}
Set $c_\alpha:=\alpha/(\alpha+2)$. In addition to \eqref{eq:mp},
define the marginal longitudinal kinetic energy density $a$ and the
marginal nonlinear density $b$ (the time-dependent version of $b$ in
Subsection~\ref{subsec:slice}) by
\[
 a(z,t):=\int_{\R^{d-1}}|\partial_z u(z,y,t)|^2\dd y,\qquad
 b(z,t):=\int_{\R^{d-1}}|u(z,y,t)|^{\alpha+2}\dd y.
\]

\begin{lemma}\label{lem:momentum}
For any $H^1(\R^d)$ solution $u\in C(I;H^1(\R^d))$ of \eqref{eq:nls},
the marginal momentum density satisfies
\begin{equation}\label{eq:momentum}
 \partial_t p=-2\partial_z a+\frac12\partial_z^3 m+c_\alpha\partial_z b
 \qquad\text{in }\mathcal D'(I\times\R).
\end{equation}
\end{lemma}

\begin{proof}
Fix a compact subinterval $I_0\subset I$, and recall $r_0=\alpha+2$,
$N(w)=|w|^\alpha w$, $u_\varepsilon=\rho_\varepsilon*u$, and
$R_\varepsilon$ from the proof of Lemma~\ref{lem:continuity} (see
\eqref{eq:commutator}--\eqref{eq:moll_nls}). Define
$q_0:=4(\alpha+2)/(d\alpha)$. Then $(q_0,r_0)$ is
Schr\"odinger-admissible with $q_0>2$ by energy subcriticality, so
the local $H^1$ Strichartz theory \cite{Caz,CW} yields
$u\in L^{q_0}(I_0;W^{1,r_0}(\R^d))$, and Young's inequality gives
\[
 \|\nabla u_\varepsilon\|_{L^{q_0}_t(I_0;L^{r_0}_x)}
 \le\|\nabla u\|_{L^{q_0}_t(I_0;L^{r_0}_x)}<\infty.
\]

Since $u_\varepsilon\in C^1(I_0;H^\ell(\R^d))$ solves
\eqref{eq:moll_nls}, we differentiate
$\im(\bar u_\varepsilon\,\partial_z u_\varepsilon)$ directly. By the
product rule,
\[
 \re\bigl(\bar u_\varepsilon\,\partial_z\Delta u_\varepsilon
          -\Delta\bar u_\varepsilon\,\partial_z u_\varepsilon\bigr)
 =-2\nabla\cdot\re(\nabla\bar u_\varepsilon\,\partial_z u_\varepsilon)
  +\frac12\partial_z\Delta(|u_\varepsilon|^2),
\]
while $N\in C^1(\mathbb C)$ ($\alpha>0$) gives
$\re(\bar u_\varepsilon\,\partial_z N(u_\varepsilon)-\overline{N(u_\varepsilon)}\,\partial_z u_\varepsilon)=c_\alpha\partial_z(|u_\varepsilon|^{\alpha+2})$
and
$\re(\bar u_\varepsilon\,\partial_z R_\varepsilon-\bar R_\varepsilon\,\partial_z u_\varepsilon)=\partial_z\re(\bar u_\varepsilon R_\varepsilon)-2\re(\bar R_\varepsilon\,\partial_z u_\varepsilon)$.
Combining these identities yields
\[
 \begin{aligned}
  \partial_t\im(\bar u_\varepsilon\,\partial_z u_\varepsilon)
  &=-2\nabla\cdot\re(\nabla\bar u_\varepsilon\,\partial_z u_\varepsilon)
    +\frac12\partial_z\Delta(|u_\varepsilon|^2)
    +c_\alpha\partial_z(|u_\varepsilon|^{\alpha+2})\\
  &\quad+\partial_z\re(\bar u_\varepsilon R_\varepsilon)
    -2\re(\bar R_\varepsilon\,\partial_z u_\varepsilon).
 \end{aligned}
\]

Test this identity against $\phi\in C_c^\infty(I_0^\circ\times\R^d)$.
For the last two terms involving $R_\varepsilon$, integrating
$\partial_z$ by parts onto $\phi$ in
$\partial_z\re(\bar u_\varepsilon R_\varepsilon)$ gives
\[
 \begin{aligned}
  &\int_{I_0}\!\int_{\R^d}
    \bigl(\partial_z\re(\bar u_\varepsilon R_\varepsilon)
          -2\re(\bar R_\varepsilon\,\partial_z u_\varepsilon)\bigr)
    \phi\dd x\dd t\\
  &\qquad=-\int_{I_0}\!\int_{\R^d}
            \bigl(\re(\bar u_\varepsilon R_\varepsilon)\,\partial_z\phi
                  +2\re(\bar R_\varepsilon\,\partial_z u_\varepsilon)\,\phi\bigr)
            \dd x\dd t.
 \end{aligned}
\]
By H\"older's inequality in $x$ and $t$, this
integral is bounded by
\[
 C_\phi\|R_\varepsilon\|_{L^\infty_t(I_0;L^{r_0'}_x)}
 \Bigl(|I_0|\|u_\varepsilon\|_{L^\infty_t(I_0;L^{r_0}_x)}
       +|I_0|^{1-1/q_0}\|\nabla u_\varepsilon\|_{L^{q_0}_t(I_0;L^{r_0}_x)}\Bigr)
 \longrightarrow 0
\]
as $\varepsilon\downarrow0$, by \eqref{eq:commutator} and the uniform
bound on $\|\nabla u_\varepsilon\|_{L^{q_0}_t(I_0;L^{r_0}_x)}$ above.
Letting $\varepsilon\downarrow0$ gives the local momentum law in
$\mathcal D'(I\times\R^d)$,
\begin{equation}\label{eq:local_momentum}
 \partial_t\im(\bar u\,\partial_z u)
 =-2\nabla\cdot\re(\nabla\bar u\,\partial_z u)
  +\frac12\partial_z\Delta(|u|^2)
  +c_\alpha\partial_z(|u|^{\alpha+2}).
\end{equation}

Finally, test \eqref{eq:local_momentum} against
$\varphi(z,t)\chi_R(y)$ as in Lemma~\ref{lem:continuity}. The error terms involving $\nabla_y\chi_R$ and $\Delta_y\chi_R$ are
bounded at each $t\in I_0$ by
$C_\varphi R^{-1}\|\nabla u(t)\|_{L^2_x}^2$ and
$C_\varphi R^{-2}M(u)$, respectively. Letting $R\to\infty$ yields
\eqref{eq:momentum} by dominated convergence.
\end{proof}

For each direction $k\in\{1,\dots,d\}$, we define the
directional virial quantity
\[
 J_k(t):=\int_{\R}G(z,t)p(z,t)\dd z
\]
and justify its differentiation directly in $H^1(\R^d)$.

\begin{lemma}\label{lem:virial_id}
The function $J_k$ is locally absolutely continuous on $I$, and for
a.e.\ $t\in I$,
\begin{equation}\label{eq:jk}
 J_k'(t)=\int_{\R}G_t p\dd z+2\int_{\R}h a\dd z-c_\alpha\int_{\R}h b\dd z
         +\frac12\int_{\R}\partial_z h\,\partial_z m\dd z.
\end{equation}
\end{lemma}

\begin{proof}
By \eqref{eq:Gh_bounds} and Lemma~\ref{lem:marginal}, $J_k(t)$ is
finite on $I$. For any $s,t\in I$,
\[
 |J_k(t)-J_k(s)|
 \le\|G(t)\|_{L^\infty_z}\|p(t)-p(s)\|_{L^1_z}
   +\|G(t)-G(s)\|_{L^2_z}\|p(s)\|_{L^2_z},
\]
which tends to $0$ as $s\to t$ by \eqref{eq:Greg} and
Lemma~\ref{lem:time}; hence $J_k\in C(I)$.

Fix $\varphi\in C_c^\infty(I)$ and choose compact intervals
$I_0,I_1\subset I$ with $\supp\varphi\subset I_0^\circ$ and
$I_0\subset I_1^\circ$. Take a nonnegative mollifier
$\tilde\rho\in C_c^\infty([-1,1]^2)$ of unit integral and set
$\tilde\rho_\varepsilon(z,t):=\varepsilon^{-2}\tilde\rho(z/\varepsilon,t/\varepsilon)$.
For $0<\varepsilon<\operatorname{dist}(I_0,\partial I_1)$, the
mollification $G_\varepsilon:=\tilde\rho_\varepsilon*G$ is smooth on
$\R\times I_0$ with $0\le G_\varepsilon\le M(u)/\theta_0$ and
$0\le\partial_z G_\varepsilon\le1$. Since
$G_t,\partial_z h\in L^2(\R\times I_1)$ by \eqref{eq:Greg}, we have
\begin{equation}\label{eq:moll_conv}
 \partial_t G_\varepsilon=\tilde\rho_\varepsilon*G_t\longrightarrow G_t,\qquad
 \partial_z^2 G_\varepsilon=\tilde\rho_\varepsilon*(\partial_z h)\longrightarrow\partial_z h
 \qquad\text{in }L^2(\R\times I_0).
\end{equation}
Passing to a sequence $\varepsilon_n\downarrow0$, we may also assume
that $G_{\varepsilon_n}\to G$ and $\partial_z G_{\varepsilon_n}\to h$
a.e.\ on $\R\times I_0$.

Choose $\tilde\chi\in C_c^\infty(\R)$ with $0\le\tilde\chi\le1$ and
$\tilde\chi=1$ on $[-1,1]$, and put
$\tilde\chi_R(z):=\tilde\chi(z/R)$. Testing \eqref{eq:momentum}
against $\psi_n(z,t):=\varphi(t)\tilde\chi_R(z)G_{\varepsilon_n}(z,t)$
and using
$\langle\partial_z^3 m,\psi_n\rangle
 =\int_I\!\int_{\R}\partial_z m\,\partial_z^2\psi_n\dd z\dd t$, we
obtain
\[
 \begin{aligned}
  &-\int_I\varphi'(t)\!\int_{\R}\tilde\chi_R G_{\varepsilon_n} p\dd z\dd t\\
  &\qquad=\int_I\varphi(t)\biggl[
     \int_{\R}\tilde\chi_R(\partial_t G_{\varepsilon_n})p\dd z
     +\int_{\R}(2a-c_\alpha b)
       (\tilde\chi_R\partial_z G_{\varepsilon_n}+\tilde\chi_R' G_{\varepsilon_n})\dd z\\
  &\qquad\quad+\frac12\int_{\R}\partial_z m
       (\tilde\chi_R\partial_z^2 G_{\varepsilon_n}
        +2\tilde\chi_R'\partial_z G_{\varepsilon_n}+\tilde\chi_R'' G_{\varepsilon_n})\dd z
   \biggr]\dd t.
 \end{aligned}
\]
Fix $R>0$ and let $n\to\infty$. Since $p,\partial_z m\in L^2(\R\times I_0)$,
the terms containing $\partial_t G_{\varepsilon_n}$ and
$\partial_z^2 G_{\varepsilon_n}$ converge by \eqref{eq:moll_conv}.
For the remaining terms, $G_{\varepsilon_n}$ and
$\partial_z G_{\varepsilon_n}$ are uniformly bounded and converge a.e.\
to $G$ and $h$, while $p,a,b,\partial_z m\in L^1(\R\times I_0)$, so
dominated convergence applies. Passing to the limit $n\to\infty$
therefore yields
\begin{equation}\label{eq:cutoff_jk}
 \begin{aligned}
  &-\int_I\varphi'(t)\!\int_{\R}\tilde\chi_R G p\dd z\dd t\\
  &\qquad=\int_I\varphi(t)\biggl[
     \int_{\R}\tilde\chi_R G_t p\dd z
     +\int_{\R}(2a-c_\alpha b)(\tilde\chi_R h+\tilde\chi_R' G)\dd z\\
  &\qquad\quad+\frac12\int_{\R}\partial_z m
       (\tilde\chi_R\partial_z h+2\tilde\chi_R' h+\tilde\chi_R'' G)\dd z
   \biggr]\dd t.
 \end{aligned}
\end{equation}

To remove the spatial cutoff, observe that at every $t\in I_0$,
\[
 \begin{aligned}
  \left|\int_{\R}\tilde\chi_R' G(2a-c_\alpha b)\dd z\right|
   &\le C R^{-1}\|G(t)\|_{L^\infty_z}
        \bigl(\|\partial_k u(t)\|_{L^2_x}^2+\|u(t)\|_{L^{\alpha+2}_x}^{\alpha+2}\bigr),\\
  \left|\int_{\R}(2\tilde\chi_R' h+\tilde\chi_R'' G)\partial_z m\dd z\right|
   &\le C\bigl(R^{-1}+R^{-2}\|G(t)\|_{L^\infty_z}\bigr)
        \|\partial_z m(t)\|_{L^1_z},
 \end{aligned}
\]
which vanish uniformly on $I_0$ as $R\to\infty$ by
\eqref{eq:marginal_bounds} and \eqref{eq:Greg}. By dominated
convergence, letting $R\to\infty$ in \eqref{eq:cutoff_jk} gives
\eqref{eq:jk} in $\mathcal D'(I)$. Since the right-hand side of
\eqref{eq:jk} lies in $L^1_{\mathrm{loc}}(I)$ by \eqref{eq:Greg} and
\eqref{eq:spatial_err} while $J_k\in C(I)$, the function $J_k$ is
locally absolutely continuous on $I$ and satisfies \eqref{eq:jk} for
a.e.\ $t\in I$.
\end{proof}

We now sum $J_k$ over $k=1,\dots,d$ with a common choice of levels
$\theta_0<\theta_1$. Using $A,\eta$ from
\eqref{eq:trap_const}, $C_{\mathrm{sl}}$ from Lemma~\ref{lem:slice},
and $C_1$ from Lemma~\ref{lem:log}, set
\begin{equation}\label{eq:params}
 \begin{gathered}
  D_{d,\alpha}:=d c_\alpha C_{\mathrm{sl}},\qquad
  \theta_1:=\left(\frac{\eta}{2D_{d,\alpha}}
                  \left(\frac{A}{M(u)}\right)^{1-\beta}\right)^{2/\alpha},\\
  L:=\max\{2,C_1/\eta\}>1,\qquad
  \theta_0:=\theta_1 e^{-L},\qquad
  C_J:=\frac{\sqrt{d}\,M(u)^{3/2}}{\theta_0}.
 \end{gathered}
\end{equation}
All parameters in \eqref{eq:params} depend only on $d$, $\alpha$,
$M(u)$, and $\delta$, and are constant in time.

\begin{proposition}\label{prop:virial}
Let $u\in C(I;H^1(\R^d))$ solve \eqref{eq:nls} under
\eqref{eq:range} and \eqref{eq:hyp}. With the parameters in
\eqref{eq:params}, the functional $J:=\sum_{k=1}^d J_k$ is locally
absolutely continuous on $I$ and satisfies
\begin{equation}\label{eq:goal}
 J'(t)\le-\eta\|\nabla u(t)\|_{L^2_x}^2,\qquad
 |J(t)|\le C_J\|\nabla u(t)\|_{L^2_x},
\end{equation}
with the first bound holding for a.e.\ $t\in I$ and the second for
all $t\in I$.
\end{proposition}

\begin{proof}
Local absolute continuity of $J$ follows immediately from
Lemma~\ref{lem:virial_id}. Fix $k\in\{1,\dots,d\}$. We estimate the
four terms on the right-hand side of \eqref{eq:jk} for a.e.\ $t\in I$.
By Lemma~\ref{lem:time}, \eqref{eq:Gh_bounds} (since $h\le1$ and
$a\ge0$), and \eqref{eq:spatial_err}, we have
\[
 \begin{gathered}
  \int_{\R}G_t p\dd z\le0,\qquad
  2\int_{\R}h a\dd z\le 2\int_{\R}a\dd z=2\|\partial_k u(t)\|_{L^2_x}^2,\\
  \frac12\int_{\R}\partial_z h\,\partial_z m\dd z
  \le\frac{C_1}{2L}\|\partial_k u(t)\|_{L^2_x}^2.
 \end{gathered}
\]
For the nonlinear term, write
\[
 -c_\alpha\int_{\R}h b\dd z
 =-c_\alpha\|u(t)\|_{L^{\alpha+2}_x}^{\alpha+2}
  +c_\alpha\int_{\R}(1-h)b\dd z.
\]
Since $0\le 1-h\le\ind_{\{m<\theta_1\}}$ by \eqref{eq:Gh_bounds},
applying Lemma~\ref{lem:slice} together with
$\|\nabla_y u(t)\|_{L^2_x}\le\|\nabla u(t)\|_{L^2_x}$, $0<\beta\le1$,
and $\|\nabla u(t)\|_{L^2_x}^2\ge A$ (by \eqref{eq:trap}, since
$r_\delta>1$) gives
\[
 \begin{aligned}
  \int_{\R}(1-h)b\dd z
  &\le\int_{\{m\le\theta_1\}}b\dd z
   \le C_{\mathrm{sl}}\theta_1^{\alpha/2}
       M(u)^{1-\beta}\|\nabla_y u(t)\|_{L^2_x}^{2\beta}\\
  &\le C_{\mathrm{sl}}\theta_1^{\alpha/2}
       M(u)^{1-\beta}\|\nabla u(t)\|_{L^2_x}^{2\beta}\\
  &\le C_{\mathrm{sl}}\theta_1^{\alpha/2}
       \left(\frac{M(u)}{A}\right)^{1-\beta}\|\nabla u(t)\|_{L^2_x}^2.
 \end{aligned}
\]
Substituting these four estimates into \eqref{eq:jk} yields, for
a.e.\ $t\in I$,
\[
 \begin{aligned}
  J_k'(t)\le{}&2\|\partial_k u(t)\|_{L^2_x}^2
               -c_\alpha\|u(t)\|_{L^{\alpha+2}_x}^{\alpha+2}\\
              &+c_\alpha C_{\mathrm{sl}}\theta_1^{\alpha/2}
                \left(\frac{M(u)}{A}\right)^{1-\beta}
                \|\nabla u(t)\|_{L^2_x}^2
               +\frac{C_1}{2L}\|\partial_k u(t)\|_{L^2_x}^2.
 \end{aligned}
\]

Summing over $k=1,\dots,d$ and recalling
$2\|\nabla u\|_{L^2_x}^2-dc_\alpha\|u\|_{L^{\alpha+2}_x}^{\alpha+2}=2K(u)$,
we obtain
\[
 J'(t)\le 2K(u(t))
         +\left(D_{d,\alpha}\theta_1^{\alpha/2}
                \left(\frac{M(u)}{A}\right)^{1-\beta}
                +\frac{C_1}{2L}\right)\|\nabla u(t)\|_{L^2_x}^2.
\]
By \eqref{eq:params}, the two terms in parentheses are equal to
$\eta/2$ and at most $\eta/2$, respectively. Combining this
with $2K(u(t))\le-2\eta\|\nabla u(t)\|_{L^2_x}^2$ from
\eqref{eq:trap} proves the first inequality in \eqref{eq:goal}.

For the bound on $|J(t)|$, \eqref{eq:Gh_bounds} and
\eqref{eq:marginal_bounds} give
\[
 |J_k(t)|\le\|G(t)\|_{L^\infty_z}\|p(t)\|_{L^1_z}
         \le\frac{M(u)^{3/2}}{\theta_0}\|\partial_k u(t)\|_{L^2_x}
\]
for each $k=1,\dots,d$. Summing in $k$ and applying Cauchy--Schwarz
yields the second inequality in \eqref{eq:goal}.
\end{proof}

\section{Proof of Theorem~\ref{thm:main} and Corollary~\ref{cor:nonpositive}}\label{sec:lifespan}

\begin{proof}[Proof of Theorem~\ref{thm:main}]
Let $J$ be the locally absolutely continuous functional from
Proposition~\ref{prop:virial}. By \eqref{eq:trap} (since $r_\delta>1$) and
\eqref{eq:goal}, we have both $\|\nabla u(t)\|_{L^2_x}^2\ge A$
and $\|\nabla u(t)\|_{L^2_x}^2\ge J(t)^2/C_J^2$ on $I$. Averaging
these two bounds in the first inequality of \eqref{eq:goal} gives
\[
 -J'(t)\ge\frac{\eta}{2}\left(A+\frac{J(t)^2}{C_J^2}\right)
 \qquad\text{for a.e.\ }t\in I.
\]
Putting $Y(t):=J(t)/(C_J\sqrt{A})$, the chain rule for locally
absolutely continuous functions yields
\[
 -\frac{d}{dt}\arctan Y(t)
 =-\frac{Y'(t)}{1+Y(t)^2}
 \ge\frac{\eta\sqrt{A}}{2C_J}
 \qquad\text{for a.e.\ }t\in I.
\]
Since $|\arctan Y|<\pi/2$, integrating over any compact interval
$[t_1,t_2]\subset I$ gives
$t_2-t_1\le 2\pi C_J/(\eta\sqrt{A})$, and taking the
supremum over $[t_1,t_2]\subset I$ yields
\begin{equation}\label{eq:lifespan_raw}
 T_*+T^*\le\frac{2\pi C_J}{\eta\sqrt{A}}.
\end{equation}

Next, we substitute \eqref{eq:params} and \eqref{eq:trap_const} into
\eqref{eq:lifespan_raw}. From \eqref{eq:params}, we have
$C_J=\sqrt{d}\,e^L M(u)^{3/2}/\theta_1$. Using
$2(1-\beta)/\alpha=1/2-s_c$, the definition of $A$ in
\eqref{eq:trap_const}, and the exponent identity
$2-s_c+\gamma(1-s_c)=1+(1-s_c)(1+\gamma)=1/s_c$, we compute
\[
 \begin{aligned}
  \frac{M(u)^{3/2}}{\theta_1\sqrt{A}}
  &=\left(\frac{2D_{d,\alpha}}{\eta}\right)^{2/\alpha}
    M(u)^{3/2}A^{-1/2}\left(\frac{M(u)}{A}\right)^{1/2-s_c}\\
  &=\left(\frac{2D_{d,\alpha}}{\eta}\right)^{2/\alpha}
    M(u)^{2-s_c}A^{-(1-s_c)}\\
  &=\left(\frac{2D_{d,\alpha}}{\eta}\right)^{2/\alpha}
    \bigl(M(Q)^\gamma\|\nabla Q\|_{L^2_x}^2\bigr)^{-(1-s_c)}
    M(u)^{1/s_c}.
 \end{aligned}
\]
Inserting this identity and $C_J=\sqrt{d}\,e^L M(u)^{3/2}/\theta_1$
into \eqref{eq:lifespan_raw} gives
\[
 T_*+T^*\le C_\delta M(u)^{1/s_c},
\]
where
\[
 C_\delta:=2\pi\sqrt{d}\,(2D_{d,\alpha})^{2/\alpha}
           \bigl(M(Q)^\gamma\|\nabla Q\|_{L^2_x}^2\bigr)^{-(1-s_c)}
           e^L\eta^{-(1+2/\alpha)}
\]
depends only on $d$, $\alpha$, and $\delta$. This proves
\eqref{eq:lifespan}. In particular, $T_*,T^*<\infty$, and the local
$H^1$ blowup alternative \cite{Caz,CW} together with mass
conservation implies $\|\nabla u(t)\|_{L^2_x}\to\infty$ as
$t\uparrow T^*$ and as $t\downarrow -T_*$.
\end{proof}

\begin{proof}[Proof of Corollary~\ref{cor:nonpositive}]
Since $u_0\ne0$, $E(u_0)\le0$, and $\nu>1$, identity
\eqref{eq:Kenergy} gives $K(u_0)<0$, while \eqref{eq:pohozaev} gives
$M(u_0)^\gamma E(u_0)\le0<M(Q)^\gamma E(Q)$. By
Lemma~\ref{lem:trapping}, the data $u_0$ satisfy \eqref{eq:hyp}, so
Theorem~\ref{thm:main} applies with $\delta=1$. When $(d,\alpha)=(2,4)$,
we have $s_c=1/2$, which yields $T_*+T^*\le C M(u)^2$.
\end{proof}

\section*{Acknowledgements}

The authors acknowledge support from the National
Natural Science Foundation of China (Grant No.~12231008).

\section*{Declarations}

\medskip
\noindent\textbf{Competing interests.}
The authors have no competing interests to declare that are relevant to
the content of this article.

\medskip
\noindent\textbf{Data availability.}
Data sharing is not applicable to this article as no datasets were
generated or analyzed during the current study.

\medskip
\noindent\textbf{Use of AI tools.}
The authors declare that generative AI tools were used during the
preparation of this manuscript. The core method and the ideas behind
its generalization originated with the authors. ChatGPT and Gemini
were used primarily to assist in deriving and checking lengthy
technical estimates, greatly facilitating the realization of these
ideas, as well as to help organize the manuscript and polish the
language. All arguments and estimates in the paper were independently
verified by the authors, who designed the logical flow and final
exposition to ensure clarity and readability. The authors take full
responsibility for the content of this article.

\end{document}